\documentclass[12pt,a4paper]{amsart}

\usepackage{amsmath}
\usepackage{amsfonts}
\usepackage{amssymb}
\usepackage{url}

\def\Z{{\Bbb Z}}
\def\Q{{\Bbb Q}}    
\def\R{{\Bbb R}}
\def\C{{\Bbb C}}

\def\fH{{\mathfrak H}}
\def\cH{{\mathcal H}}

\newtheorem{theorem}{Theorem}[section]
\newtheorem{lemma}[theorem]{Lemma}
\newtheorem{prop}[theorem]{Proposition}

\newtheorem{definition}[theorem]{Definition}
\newtheorem{remark}[theorem]{Remark}

\begin{document}
\title[Jacobi forms and Siegel modular forms]
{Jacobi forms and Siegel modular forms of half-integral weight for higher levels}
\author{Tomoyoshi Ibukiyama}
\address{Department of Mathematics, Graduate School of Science, The University of Osaka,
Machikaneyama 1-1, Toyonaka, Osaka, 560-0043 Japan}
\email{ibukiyam@math.sci.osaka-u.ac.jp }
\thanks{The author is supported by 
Japan Society of the Promotion of Science,
Kakenhi Grant Number JP26K06764}

\maketitle
\begin{abstract}
It is well known that the space of Jacobi forms of index one for the full Jacobi group
of any degree correspond bijectively with the plus-subspace of 
Siegel modular forms of half-integral weight of level $4$.
We generalize this completely to the case of congruence subgroups of any level $N$. 
That is, we will show a Hecke equivariant correspondence between 
holomorphic or skew-holomorphic 
Jacobi forms of $\Gamma_0(N)$ of index one and
the plus-subspace of Siegel modular forms of half-integral weight of $\Gamma_0(4N)$ of any degree 
including the case of any vector valued weight and with characters.
\end{abstract}
 
\section{Introduction}
We consider a Jacobi form $F$ on $\fH_n\times \C^n$
with respect to a discrete subgroup $\Gamma$,  
where $\fH_n$ is the Siegel upper half space of degree $n$. 
When $\Gamma$ is the Siegel modular group of level 
one, the space of Jacobi forms of index one of weight $k$ 
corresponds bijectively to the so-called plus-subspace of Siegel modular forms
of $\Gamma_0(4)$ of weight $k-1/2$, and this bijection commutes with the action of Hecke operators. 
(For the case $n=1$, see \cite{eichlerzagier} for a holomorphic case and \cite{skoruppa} 
for a skew-holomorphic case. For $n\geq 2$, see 
\cite{ibujacobi}, \cite{hayashidaibu}  and \cite{hayashida} for each case.)
We generalize this Hecke equivariant bijection to the case between the space of Jacobi forms of  
the congruence subgroup $\Gamma_0(N)$ of any level $N$ of weight $det^k \rho_0$ of 
index one 
and a newly defined plus-subspace of 
Siegel modular forms of $\Gamma_0(4N)$ of weight $det^{k-1/2}\rho_0$,
where $\rho_0$ is any rational representation of $GL_n(\C)$ not divisible by $det$.
For $n=1$, the case of general level has been treated  for example in 
\cite{kramer}. 
For the case $n\geq 2$, the results have been announced in \cite{iburims} p. 33 Theorem 8.1 
without proof. Here we will give a complete proof of the claim.
For $N=1$, this type of generalization for any rational representations was first treated in 
\cite{kimura}.   

By the way, when $N=1$ and $n=2$, it is known that there exists 
a Shimura-type correspondence 
between Siegel modular forms of weight $det^k Sym(j)$ for odd $k\geq 3$ and even $j$ 
 and Siegel modular forms  in the plus-subspace of weight $det^{(j+5)/2}Sym(k-3)$ of level $4$, where 
$Sym(j)$ denotes the symmetric tensor representation of degree $j$. 
(See \cite{ibuhalf}, \cite{iburevised}, \cite{ishimoto}. For the generalization for even $k$, 
see \cite{ishimoto2}).
This suggests that our definition of the plus-subspace is reasonable for general levels, 
and the formulation by 
Jacobi forms would be more essential for a problem on correspondence of this type, 
though any such explicit Shimura type correspondence does not seem to be known 
for general levels. 
By the way, the dimensions of holomorphic Jacobi forms and of 
the corresponding plus-subspaces are explicitly known in \cite{aokiibu}
for levels $N=1$, $2$, $3$, $4$ for $n=2$.

This paper is organized as follows. In section 2, we review the fundamental definition of 
holomorphic and skew-holomorphic Jacobi forms. In particular, we will explain the behaviour at cusps
precisely since 
it is more important for general congruence subgroups which have many cusps.
In section 3, we define the space of Siegel modular forms of half-integral weight and 
its plus-subspace. In section 4, we will see that $\Gamma_0(N)$ and $\Gamma_0(4N)$
are generated by smaller subgroups and special concrete generators.
The results of this section are main difference from the case $N=1$, where generators of 
$\Gamma_0(4)$ are more concretely given. 
In section 5, we give several transformation formulas of theta series which 
will be used later. In section 6, we prove Theorem \ref{bijection} which claims 
the existence of the bijection between our spaces. 
In section 7, we define actions of Hecke operators and show Theorem \ref{Heckecomparison}, 
which claims that the bijection is Hecke equivariant.  

Notation: For any matrix $x$, we denote by $x^t$ the transposed matrix of $x$. 
We sometimes write $(x^t)^{-1}$ as $x^{-t}$. 
Every vector in the paper will be a row vector if it is without superscript $*^t$. 
For a real symmetric matrix $S$, we write $S>0$ if 
$S$ is positive definite and $S\geq 0$ if $S$ is positive semi-definite.

\section{Fundamentals on Jacobi forms}
In this section, we review fundamental known results on holomorphic and skew-holomorphic 
Jacobi forms of index one. In particular, we carefully define skew-holomorphic 
Jacobi forms,  and prove the Koecher principle when $n\geq 2$, which is known 
by Ziegler \cite{ziegler} for holomorphic case.

For any positive integer $n$, let $Sp(n,\R)$ be the 
symplectic group of degree $n$ (of size $2n)$:
\[
Sp(n,\R)=\{g\in SL(2n,\R):g^t\,Jg=J\},
\]
where $J=\begin{pmatrix} 0_n & -1_n \\ 1_n & 0_n \end{pmatrix}$.
We denote by $\fH_n$ the Siegel upper half space of degree $n$:
\[
\fH_{n}=\{Z=X+iY\in M_{n}(\C); X=X^t, Y=Y^t \in M_n(\R) \text{ with }Y>0\}.
\] 
The group $Sp(n,\R)$ acts on $\fH_n$ in the usual manner.
We sometimes regard $Sp(n,\R)$ as a subgroup of $Sp(n+1,\R)$ by the embedding 
\[
Sp(n,\R)\ni \begin{pmatrix} a & b \\ c & d \end{pmatrix}
\rightarrow \begin{pmatrix} a & 0 & b & 0 \\ 0 & 1 & 0 & 0 \\
c & 0 & d & 0 \\ 0 & 0 & 0 & 1 \end{pmatrix}\in Sp(n+1,\R).
\]
For any row vectors $\lambda$, $\mu\in \R^n$ and a scalar $\kappa \in \R$, 
we embed $[(\lambda,\mu),\kappa]\in \R^n\times \R^n\times \R$ 
into $Sp(n+1,\R)$ by 
\[
[(\lambda,\mu),\kappa]\rightarrow \begin{pmatrix}  1_n & 0 & 0 & \mu^t\\
\lambda & 1 & \mu & \kappa \\ 0 & 0 & 1 & -\lambda^t \\ 0 & 0 &0 & 1 \end{pmatrix}
\in Sp(n+1,\R).
\]
We define a multiplication of $[(\lambda,\mu),\kappa]$ as a subgroup of $Sp(n+1.\R)$ 
and call this group  $\cH_n(\R)=\{[(\lambda,\mu),\kappa]\}$ the Heisenberg group.
The semi-direct product $Sp(n,\R)\ltimes \cH_n(\R)$ in $Sp(n+1,\R)$ forms a group and 
is called a real Jacobi group of degree $n$.
For any ring $R\subset \R$, we put 
\[
\cH_n(R)=\{[(\lambda,\mu),\kappa]\in \cH_n(\R);\lambda,\mu\in R^n,\kappa\in R\}.
\]
For a function $F(\tau,z)$ that is holomorphic with respect to $z$
and $X=[(\lambda,\mu),\kappa]\in \cH_n(\R)$, we write 
\begin{equation}\label{realHeisen}
(F|[X])(\tau,z)=e(\lambda\tau\lambda^t+2\lambda z^t+\kappa)F(\tau,z+\lambda\tau+z),
\end{equation}
where we write $e(x)=e^{2\pi i x}$ for any $x \in \C$.

\subsection{The theta expansion}
Let $V$ be a finite-dimensional vector space over $\C$. 
For a $V$-valued function $F(\tau,z)$ of $\fH_n\times \C^n$ holomorphic with respect to $z$, 
we consider the following condition (condition for automorphy of index one).
\begin{equation}\label{Heisenbergauto} 
F|[X]=F \text{ for all $X\in \cH_n(\Z)$}.
\end{equation}
In other words, this means that 
\[
F(\tau,z+\lambda\tau+\mu)=e(-\lambda\tau\lambda^t-2\lambda z^t)F(\tau,z)
\]
for any $\lambda$, $\mu\in \Z^n$. 
For any $\nu\in (\Z/2\Z)^n$, we put 
\[
\vartheta_{\nu}(\tau,z)=\sum_{p\in \Z^n}e\biggl((p+\frac{\nu}{2})\tau(p+\frac{\nu}{2})^t+(2p+\nu)z^t\biggr).
\]
Then we can show that $\vartheta_{\nu}(\tau,z)|[X]=\vartheta_{\nu}(\tau,z)$ 
by substituting $p$ by $p+\lambda$.
The following lemma is well known in the theory of abelian functions.
 
\begin{lemma}
Assume that a function $F(\tau,z)$ is holomorphic with respect to $z$ satisfying the 
condition \eqref{Heisenbergauto}. Then there exist $V$-valued functions $b_{\nu}(\tau)$ 
for each $\nu \in (\Z/2\Z)^n$ 
such that 
\[
F(\tau,z)=\sum_{\nu\in (\Z/2\Z)^n}b_{\nu}(\tau)\vartheta_{\nu}(\tau,z).
\]
\end{lemma}

\begin{proof}
We review the proof for readers' convenience. 
By \eqref{Heisenbergauto}, we have $F(\tau,z+\mu)=F(\tau,z)$ for any $\mu\in \Z^n$. 
Since we assumed that $F(\tau,z)$ is 
holomophic with respect to $z$, we have the Fourier expansion 
$F(\tau,z)=\sum_{r\in \Z^n}h_r(\tau)e(rz^t)$, where $h_r(\tau)$ are 
$V$-valued functions of $\tau$.
Since $F(\tau,z+\lambda\tau)=e(-\lambda\tau\lambda^t-2\lambda z^t)F(\tau,z)$, 
we have 
\[
\sum_{r\in \Z^n}h_r(\tau)e(r\tau\lambda^t)e(r z^t)=\sum_{r\in \Z^n}e(-\lambda\tau\lambda^t)h_r(\tau)e((r-2\lambda)z^t).
\]
By the uniqueness of the Fourier expansion, we have 
\[
h_r(\tau)e(r\tau\lambda^t)=h_{r+2\lambda}(\tau)e(-\lambda\tau\lambda^t).
\]
So for each $\nu\in (\Z/2\Z)^n$, we have 
\begin{align*}
h_{2p+\nu}(\tau)& =h_{\nu}(\tau)e(-\frac{\nu\tau\nu^t}{4})\times 
e(p\tau p^t)e(\nu\tau p^t)e(\frac{\nu\tau\nu^t}{4})
\\ & = h_{\nu}(\tau)e(-\frac{\nu\tau\nu^t}{4})e\biggl((p+\frac{\nu}{2})\tau(p+\frac{\nu}{2})^t)\biggr).
\end{align*}
So we have 
\[
\sum_{p\in \Z^n}h_{2p+\nu}(\tau)e((2p+\nu)z^t)=h_{\nu}(\tau)e(-\frac{\nu\tau\nu^t}{4})\vartheta_{\nu}(\tau,z).
\]
So if we write $b_{\nu}(\tau)=h_{\nu}(\tau)e(-\frac{\nu\tau\nu^t}{4})$, then we have 
\[
F(\tau,z)=\sum_{\nu\in (\Z/2\Z)^n}b_{\nu}(\tau)\vartheta_{\nu}(\tau,z).
\]
\end{proof}

We call this a theta expansion. Later we will consider the case when $b_{\nu}(\tau)$ is holomorphic 
or anti-holomorphic with respect to $\tau$.

\subsection{Automorphy with respect to $\Gamma_0(N)$}
We put $Sp(n,\Z)=Sp(n,\R)\cap M_{2n}(\Z)$. 
For any fixed positive integer $N$, we define
\[
\Gamma_0(N)=\biggl\{g=\begin{pmatrix} a & b \\ c & d \end{pmatrix}\in Sp(n,\Z);
c\equiv 0 \bmod N\biggr\}.
\]
For a character $\chi$ of $(\Z/N\Z)^{\times}$ (which might be non-primitive 
as a Dirichlet character), we define a character of 
$\Gamma_0(N)$ by $\chi(M)=\chi(\det(d))$ for $M = \begin{pmatrix} a & b \\ c & d \end{pmatrix}$.
For any $g=\begin{pmatrix} a & b \\ c & d \end{pmatrix}\in Sp(n,\R)$, we define an action on $(\tau,z)\in \fH_n\times \C^n$ by 
\[
g(\tau,z)=(g\tau, z(c\tau+d)^{-1}), \text{ where we put } g\tau=(a\tau+b)(c\tau+d)^{-1}.
\]
Let $(\rho_0,V)$ be an irreducible rational representation of $GL(n,\C)$ corresponding to a 
Young diagram with depth less than $n$, that is, 
the representation corresponding to some dominant integral weight $(\lambda_1,\ldots, \lambda_n)$ ($\lambda_1\geq \cdots \geq \lambda_n=0$).
Then any rational representation of $GL_n(\C)$ is written as $\rho=\det^k \rho_0$ and 
 $\rho_0$ is a representation not divisible by $\det$. 
It is well known that any $\rho$ is the scalar extension to $\C$ of a representation 
defined over $\Q$ (\cite{kraftprocesi} \S. 5.8).
In particular, with respect to a suitable basis, we have 
$\overline{\rho(g)}=\rho(\bar{g})$ for any 
$g\in GL_n(\C)$, where $\bar{*}$ denotes the complex conjugation of $*$. 
We fix such a basis throughout the paper.
For $g=\begin{pmatrix} a & b \\ c & d \end{pmatrix} \in Sp(n,\R)$ 
and a positive integer $k$, we define 
\begin{align*}
J_{k,\rho_0,holo}(g,\tau) & =\det(c\tau+d)^k \rho_0(c\tau+d),\\
J_{k,\rho_0,skew}(g,\tau)& = \overline{\det(c\tau+d)}^{k-1}|\det(c\tau+d)|\overline{\rho_0(c\tau+d)}.
\end{align*}
For $g\in Sp(n,\R)$, we define two actions.
\begin{align*}
(F|_{det^k\rho_0,holo}[g])(\tau,z)& =e(-z(c\tau+d)^{-1}cz^t)J_{k,\rho_0,holo}(g,\tau)^{-1}F(g(\tau,z)), \\
(F|_{\det^k\rho_0,skew}[g])(\tau,z)& = e(-z(c\tau+d)^{-1}cz^t)J_{k,\rho_0,skew}(g,\tau)^{-1}F(g(\tau,z)).
\end{align*}
Together with the action of $\cH_n(\R)$ defined by \eqref{realHeisen},  an action of the real Jacobi group 
on functions on $\fH_n\times \C$ is defined. 

We consider following two kinds of conditions.
\begin{align}\label{holoauto}
F|_{\det^k \rho_0,holo}[M]& =\chi(M)F(\tau,z) \text{ for all $M \in \Gamma_0(N)$,} 
\\ \label{antiholoauto}
F|_{\det^k \rho_0,skew}[M]& =\chi(M)F(\tau,z) \text{ for all $M \in \Gamma_0(N)$}.
\end{align}
We sometimes abbreviate $F|_{\det^k\rho_0,*}[g]$ as 
$F|_{k,\rho_0,*}[g]=F|[g]$ for $*=holo$ or $skew$.

To define holomorphic or skew holomorphic Jacobi forms, besides the conditions \eqref{Heisenbergauto},  and \eqref{holoauto} or \eqref{antiholoauto}, we need regularity conditions at cusps.
For $g\in Sp(n,\R)$ and any function $f(\tau,z)$ on 
$\fH_n\times \C$, we define
\[
f|_{1/2}[g]=J_{1/2}(g,\tau)^{-1}e(-z(c\tau+d)^{-1}cz^t)f(g(\tau,z))
\]
where we write $J_{1/2}(g,\tau)=\det(c\tau+d)^{1/2}$, which depends on a choice of
branch of $\det(c\tau+d)^{1/2}$ (This is defined up to $\pm 1$ 
but well-defind function on $\fH_n$ for a fixed $g$ since $\fH_n$ is simply connected).
We always fix a branch when we consider $J_{1/2}$. This is not an automorphy factor, but 
it is well known that for any $g \in Sp(n,\Z)$, we have
\[
(\vartheta_{\nu}(\tau,z)|_{1/2}[g])_{\nu \in (\Z/2\Z)^n}=(\vartheta_{\nu}(\tau,z))_{\nu\in (\Z/2\Z)^n}R(g)
\]
for some $2^n\times 2^n$ constant matrix $R(g)$.
We have $g^{-1}[(\lambda,\mu),\kappa]g=[(\lambda,\mu)g,\kappa]$ for any $g\in Sp(n,\Z)$, 
so if $g\in Sp(n,\Z)$, then $g^{-1}\cH_n(\Z)g=\cH_n(\Z)$ and 
we have $(F|[g])|[X]=F|[g]$.
So for $g\in Sp(n,\Z)$, we have 
\[
F|[g]=\sum_{\nu}b_{\nu}^{g}(\tau)\vartheta_{\nu}(\tau,z)
\]
for some functions $b_{\nu}^{g}(\tau)$. 
Obviously, we have 
\[
J_{k,\rho_0,*}(g,\tau)=J_{k-1/2,\rho_0,*}(g,\tau)\times
e(-z(c\tau+d)^{-1}cz^t)J_{1/2}(g,\tau),
\]
where $J_{k-1/2,\rho_0,*}$ is defined by 
\begin{align*}
J_{k-1/2,\rho_0.holo}(g,\tau)& =\det(c\tau+d)^{k-1/2}\rho_0(c\tau+d),\\
J_{k-1/2,\rho_0,skew}(g,\tau) & = \overline{\det(c\tau+d)^{k-1/2}}\overline{\rho_0(c\tau+d)},
\end{align*}
fixing a branch of $\det(c\tau+d)^{1/2}$.
So we have 
\[
F|[g]=\sum_{\nu\in(\Z/2\Z)^n}\bigl(b_{\nu}|[g]\bigr)
\cdot\bigl(\vartheta_{\nu}(\tau,z)|_{1/2}[g]\bigr),
\]
where we put $(b_{\nu}|[g])(\tau)=J_{k-1/2,\rho_0,*}(g,\tau)^{-1}b_{\nu}(g\tau)$
for $*=holo$ or $skew$. 
So it is obvious that $b_{\nu}^g(\tau)$ is a linear 
combination of $(b_{\mu}|[g])(\tau)$ for $\mu\in (\Z/2\Z)$ and vice versa.

Next, we consider two cases: the case where $b_{\nu}(\tau)$ are all holomorphic, or the case
where $b_{\nu}(\tau)$ are all anti-holomorphic.
In each case, it is clear that $b_{\nu}^g(\tau)$ is again holomorphic, or anti-holomorphic.

For any ring $R$, we denote by $Sym_n(R)$ the set of $n\times n$ symmetric matrices.
For $s \in Sym_n(\R)$, we put 
\[
u(s)=\begin{pmatrix} 1_n & s \\ 0 & 1_n \end{pmatrix} \in Sp(n,\R).
\]  
We write $L=L_n=Sym_n(\Z)$ and $L^*$ the module of half-integral symmetric 
matrices.
For $g\in Sp(n,\Z)$, we define a subset $L_g$ of 
$Sym_n(\Q)$ by 
\[
L_g=\{s\in Sym_n(\Q); u(s)\in g^{-1}\Gamma_0(N)g, \quad \chi(gu(s)g^{-1})=1\}.
\]
Here the condition $\chi(gu(s)g^{-1})=1$ is not automatic.
It is clear that $L_g\subset L$, and we can also see easily that $NL\subset L_g$,
so $L_g$ is a sublattice of $L$. 
We define the dual $L_g^*$ of $L_g$ by 
\[
L_g^*=\{T\in Sym_n(\Q);Tr(Ts)\in \Z \text{ for all $s\in L_g$}\}.
\]
Then $L^*$ is the dual of $L$ and we have $L_g^*\subset L^*$.
For any function $F(\tau,z)$ on $\fH_n\times \C^n$, assume that 
$F|_{\det^k \rho_0,*}[g]=\chi(g)F$ for all $g\in \Gamma_0(N)$,
where $*$ is holo or skew.
Then for $s\in L_g$, we have 
\[
(F|[g])|[u(s)]=F|[gu(s)g^{-1}]|[g]=F|[g],
\]
so for any $s\in L_g^*$, we have 
\[
(F|[g])(\tau+s,z)=F|[g].
\]
On the other hand, we have 
\[
\vartheta_{\nu}(\tau+s,z)=e\bigl(\frac{\nu s\nu^t}{4}\bigr)\vartheta_{\nu}(\tau,z).
\]
By the uniqueness of the theta expansion, we have 
\begin{equation}\label{brelation}
b_{\nu}^g(\tau+s)e(\frac{\nu s\nu^t}{4})=b_{\nu}^g(\tau).
\end{equation}
If $b_{\nu}^g(\tau)$ is holomorphic, then we may write 
\[
b_{\nu}(\tau)=\sum_{T_1}B_{\nu}^g(T_1)e(Tr(T_1\tau)),
\]
and if $b_{\nu}^g$ is anti-holomorphic, then we may write 
\[
b_{\nu}^g(\tau)=\sum_{T_1}B_{\nu}^g(T_1)e(Tr(T_1\bar{\tau})).
\]
In both cases, by \eqref{brelation} we have 
\[
e\bigl(Tr(T_1+ \frac{\nu^t\nu}{4})s\bigr)=1,
\]
for any $s\in L_g^*$. This means $T_1+\frac{\nu^t\nu}{4}\in L_g^*$. 
So writing $T_0=T_1+\frac{\nu^t\nu}{4}\in L_g^*$, we have 
\begin{equation}\label{bholo}
b_{\nu}^{g}(\tau)=\sum_{T_0\in L_g^*}B_{\nu}^g(T_0-\frac{\nu^t\nu}{4})e(Tr((T_0-\frac{\nu^t\nu}{4})\tau)),
\end{equation}
or
\begin{equation}\label{bskew}
b_{\nu}^{g}(\tau)=\sum_{T_0\in L_g^*}B_{\nu}^g(T_0-\frac{\nu^t\nu}{4})e(Tr((T_0-\frac{\nu^t\nu}{4})\bar{\tau}).
\end{equation}
Now we write the whole Fourier expansion of $F(\tau,z)|[g]$.
For $\nu\in (\Z/2\Z)^n$, we have 
\[
\vartheta_{\nu}(\tau,z)=\sum_{r\equiv \nu\bmod 2}e(\frac{r\tau r^t}{4})e(rz^t).
\]
When $F$ is holomorphic, we define $A^g(T,r)$ by 
\begin{equation}\label{holoA}
(F|[g])(\tau,z)=\sum_{T\in L_g^*}A^g(T,r)e(Tr(T\tau))e(rz^t).
\end{equation}
Here in the notation before, we have $T=T_0-\frac{\nu^t\nu}{4}+\frac{r^tr}{4}$
which also belongs to $L_g^*$.
Then we have 
\[
A^g(T,r)=B_{\nu}^g\biggl(T_0-\frac{\nu^t\nu}{4}\biggr)=B_{\nu}^g\biggl(T-\frac{r^tr}{4}\biggr).
\]
In particular, $A(T,r)$ depends only on $T-\frac{r^tr}{4}$.
When $F$ is skew-holomorphic, noting that $\bar{\tau}=\tau-2i{\rm Im}(\tau)$,
we have 
\begin{equation}\label{skewA}
(F|[g])(\tau,z)=\sum_{T\in L_g^*}A^g(T,r)e(Tr(T\tau))e\biggl(Tr\bigl(-2i(T-\frac{r^tr}{4}){\rm Im}(\tau)\bigr)\biggr)e(rz^t).
\end{equation}
Again we have $A^g(T,r)=B_{\nu}^g(T_0-\nu^t\nu/4)=B_{\nu}^g(T-r^tr/4)$,
which depends only on $T-\frac{r^tr}{4}$. 
Usual definition of the skew-holomorphic Jacobi forms assume
the Fourier expansion in the shape of \eqref{skewA}. Here we started slightly 
differently. 

Now we temporary define {\it regularity conditions} of $F$ at cusps 
corresponding to $g\in Sp(n,\Z)$. (Later we explain the case $g\in Sp(n,\Q)$).
When $F$ is holomorphic with respect to both $\tau$ and $z$, we consider a following condition:
\begin{multline}\label{cuspconditionholo}
\text{The Fourier coefficient }  B_{\nu}^{g}(T-\frac{\nu^t\nu}{4})=0 \text{ unless }T-\frac{\nu^t\nu}{4}\geq 0
\\ \text{for each $g\in Sp(n,\Z)$}.
\end{multline}
When all $b_{\nu}(\tau)$ are anti-holomorphic, we consider a following condition:
\begin{multline}\label{cuspconditionskew}
\text{The Fourier coefficient } B^g_{\nu}(T-\frac{\nu^t\nu}{4})=0 \text{ unless } T-\frac{\nu^t\nu}{4}\leq 0
\\ \text{for each $g \in Sp(n,\Z)$}.
\end{multline}

\begin{definition}
Let $F(\tau,z)$ be a function on $\fH_n\times \C^n$ holomorphic with respect to $z$.\\
(i) A function $F$ is called a holomorphic Jacobi form of $\Gamma_0(N)$ of weight $\det^k \rho_0$ 
with character $\chi$  if it satisfies \eqref{Heisenbergauto} with $b_{\nu}(\tau)$ holomorphic, 
\eqref{holoauto},  and \eqref{cuspconditionholo}. \\ 
(ii) The function $F$ is called a skew-holomorphic Jacobi form of weight $\det^k \rho_0$ of 
$\Gamma_0(N)$ 
with character $\chi$ if it satisfies \eqref{Heisenbergauto} with $b_{\nu}(\tau)$ anti-holomorphic, 
\eqref{antiholoauto}, and \eqref{cuspconditionskew}.
\\ 
(iii) A holomorphic Jacobi form $F$ 
is called a cusp form if for every $g\in Sp(n,\Z)$, we have 
$B_{\nu}^g(T-\frac{\nu^t\nu}{4})=0$ unless 
$T-\nu^t\nu/4>0$, and a skew-holomorphic form $F$  
is called a cusp form if $B_{\nu}^g(T-\frac{\nu-t\nu}{4})=0$ unless $T-\frac{\nu^t\nu}{4}<0$.
\end{definition}
The spaces of holomorphic and skew-holomorphic Jacobi forms defined above are written as 
$J_{\det^k \rho_0,holo}(\Gamma_0(N),\chi)$ and $J_{\det^k \rho_0,skew}(\Gamma_0(N),\chi)$,
respectively. We sometimes abbreviate the subscript $\det^k \rho_0$ by $\{k,\rho_0\}$.
The space of cusp forms are written as 
$J_{k,\rho_0,*}^{cusp}(\Gamma_0(N),\chi)$ 
for $*=holo$ or $skew$, respectively. 

Now we give an elementary supplement for 
the case $g\in Sp(n,\Q)$, since later we will need the behaviour of $F$ 
at cusps corresponding to elements of $Sp(n,\Q)$. 

\begin{prop}\label{cusprational}
We fix $g_0 \in Sp(n,\Q)$. 
(i) For $F\in J_{k,\rho_0,holo}(\Gamma_0(N),\chi)$, we have 
\[
(F|_{k,\rho_0,holo}[g_0])(\tau,z)=\sum_{T_0\in M_{g_0},R_{g_0}}A^g(T_0,r_0)
e\biggl(Tr((T_0-\frac{r_0^tr_0}{4})\tau)\biggr)e(r_0z^t),
\]
for some constant vectors $A^g(T_0,r_0)\in V$, where $M_{g_0}\subset Sym_n(\Q)$ and $R_{g_0}\subset \Q^n$ are certain lattices
determined by $g_0$.
\\
(ii) For $F \in J_{k,\rho_0,skew}(\Gamma_0(N),\chi)$, we have 
\[
F|_{k,\rho_0,skew}[g_0](\tau,z)=
\sum_{T_0\in M_{g_0}}A^g(T_0,r_0)e\biggl(Tr(T_0\tau-2i(T_0-\frac{r_0^tr_0}{4})Im(\tau)\biggr)e(r_0z^t),
\]
for some constant vectors $A^g(T_0,r_0)\in V$, where $M_{g_0}$ and $R_{g_0}$ are lattices as above and $Im(\tau)$ is the imaginary part of $\tau$.
\end{prop}

\begin{proof}
We denote by $P_0(\Q)$ a maximal parabolic subgroup of $Sp(n,\Q)$ defined by  
\[
P_0(\Q)=\left\{\begin{pmatrix} v& w \\ 0_n & (v^t)^{-1} \end{pmatrix};v\in GL_n(\Q)\right\}
\cap Sp(n,\Q).
\]
It is well known that $Sp(n,\Q)=Sp(n,\Z)\cdot P_0(\Q)$, so we write 
$g_1=g\begin{pmatrix} v & w \\ 0 & (v^t)^{-1}\end{pmatrix}$ with $g\in Sp(n,\Z)$.
By using the Fourier expansion of $F|[g]$, we have 
\[
(F|[g])[p]=\sum_{\nu}(b_{\nu}^g(\tau)|[p])\vartheta_{\nu}(v\tau v^t,zv^t)
\]
Changing $\tau$ by $v^t\tau v$ and $r$ by $rv^t$ in the expression of $F|[g]$,
we have the result. 
\end{proof}

It is clear that 
the conditions at cusps for $g\in Sp(n,\Z)$ are equivalent to the conditions 
$A^{g_1}(T_0,r_0)=0$ for any $g_1 \in Sp(n,\Q)$ unless $T_0-\frac{r_0^tr_0}{4}\geq 0$ and $\leq 0$ 
for holomorphic and skew-holomorphic forms,
respectively. 
The conditions for cusp forms are 
$A^{g_1}(T_0,r_0)=0$ unless 
$T_0-\frac{r_0^tr_0}{4}>0$ and $T_0-\frac{r_0^tr_0}{4}<0$ respectively. 

\subsection{Koecher principle}
We prove the Koecher principle for holomorphic or skew-holomorphic Jacobi forms
which asserts that the vanishing conditions of the Fourier coefficients at cusps are automatically 
satisfied for $n\geq 2$. 
The case of holomorphic Jacobi forms has been already shown in \cite{ziegler} but our proof here is 
slightly different from his.

\begin{prop}\label{Koecher}
Assume that $F(\tau,z)$ satisfies \eqref{Heisenbergauto}, \eqref{holoauto} 
with $b_{\nu}(\tau)$ holomorphic, or 
\eqref{Heisenbergauto}, \eqref{antiholoauto} with $b_{\nu}(\tau)$ anti-holomorphic.
Assume $n\geq 2$. Then for each case, 
the condition \eqref{cuspconditionholo} or \eqref{cuspconditionskew}
is satisfied automatically.
\end{prop}

First, we quote the following lemma. 
\begin{lemma}[\cite{koecher}, \cite{cartan}]\label{koecherlemma}
Let $(\rho,V)$ be a representation of $GL_n(\C)$ and 
$f(\tau)$ be a $V$-valued holomorphic function on $\fH_n$. 
Assume the following (i) and (ii).
\\
(i) For a fixed lattice $L\subset Sym_n(\Q)$, we have  
$f(\tau+x)=f(\tau)$ for all $x\in L$.\\
(ii) For a subgroup $\Gamma$ of $SL(n,Z)$ of finite index, we have 
\[
f(U\tau U^t)=\rho(U)f(\tau) \text{ for any $U\in \Gamma$}.
\]
By (i), we have the Fourier expansion $f(\tau)=\sum_{T\in L^*}a(T)e(Tr(T\tau))$.
Then we have $a(T)=0$ unless $T \geq 0$.
\end{lemma}

\begin{proof}[Proof of Proposition \ref{Koecher}]
Using Lemme \ref{koecherlemma}, we prove the proposition \ref{Koecher}.
For any $g \in Sp(n,\Z)$, we put 
\[
F|[g]=\sum_{\nu\in (\Z/2\Z)^n}b_{\nu}^g(\tau)\vartheta_{\nu}(\tau,z).
\]
For each $g \in Sp(n,\Z)$, define a lattice $L_g$ in $Sym_n(\Z)$ as before
and put $M_g=4L_g$. 
For any $s\in 4Sym_n(\Z)$, we have  
$\vartheta_{\nu}(\tau+s,z)=\vartheta_{\nu}(\tau,z)$, so also for any $s\in M_g$. 
By the uniqueness of the theta 
expansion, we have 
$b_{\nu}^g(\tau+s)=b_{\nu}^g(\tau)$ for $s \in M_g$. 
Since $b_{\nu}$ is holomorphic, or anti-holomorphic,  
for each case, we have 
\[
b_{\nu}^g(\tau)=\sum_{T\in M_g^*}a^g(T,\nu)e(Tr(T\tau))
\]
or
\[
\overline{b_{\nu}^g(\tau)}=\sum_{T\in M_g^*}\overline{a^g(N,\nu)}e(-Tr(T\tau)).
\]
For $U\in GL_n(\R)$, write
\[
t(U)=\begin{pmatrix} U & 0 \\ 0 & U^{-t} \end{pmatrix}.
\]
Then there exists a finite-index subgroup $\Gamma_0$ of $SL(n,\Z)$ such that 
\[
\{t(U);U\in \Gamma_0\}\subset g^{-1}\Gamma_0(N) g.
\]
For any $U\in \Gamma_0$, we have 
\[
F|[g]|t(U)=F|[g]
\]
For $U \in SL(n,\Z)$, we have  
\[
\vartheta_{\nu}(U\tau U^t,zU^t)=\vartheta_{\nu U}(\tau,z).
\]
So if we define $\Gamma_1=\{U\in \Gamma_0:U\equiv 1_n \bmod 2\}$,
then $\vartheta_{\nu}(U\tau U^t,zU^{t})=\vartheta_{\nu}(\tau,z)$.
Since $F|[t(U)]=F$, we have 
$b_{\nu}(U\tau U^t)=\rho_0(U)b_{\nu}(\tau)$. 
So when $b_{\nu}$ is holomorphic, by Lemma \ref{koecherlemma}, 
we have $a^g(T,\nu)=0$ unless $N\geq 0$.
When $b_{\nu}$ is anti-holomorphic, then 
\[
\overline{b_{\nu}(U\tau U^t)}=\sum_{T\in M_g^*}\overline{a^g(T,\nu})e(-Tr(TU\tau U^t))
=\overline{b_{\nu}(\tau)}.
\]
So we have $a^g(T,\nu)=0$ unless $T\leq 0$. 
\end{proof}

\section{Siegel modular forms of half-integral weight}
We put $\vartheta(\tau):=\vartheta_{0}(\tau,0)=\sum_{p\in \Z^n}e(p\tau p^t)$. 
It is well known that 
\[
\vartheta(\gamma\tau)^2=\vartheta(\tau)^2\det(c\tau+d)\psi(\gamma)
\]
for any $\gamma\in \Gamma_0(4)$, so it is reasonable to define half-integral weight 
modular form by taking $\vartheta(\gamma\tau)/\vartheta(\tau)$ as  
an automorphy factor of weight $1/2$ as in Shimura \cite{shimura}.
Let $\rho_0$ be as before. We consider a $V$-valued 
holomorphic function $f(\tau)$. For a character of $(\Z/N\Z)^{\times}$, we define 
a character of $\Gamma_0(4N)$ as before. For $\psi(x)=\left(\frac{-1}{x}\right)$, 
we also define a characte of $\Gamma_0(4N)$ as $\psi(\det(D))$.
Then $f$ is said to be a modular form of half-integral 
weight $det^{k-1/2}\rho_0$ of $\Gamma_0(4N)$ with character $\chi\cdot \psi^{\ell}$ if it satisfies  
\[
f(\gamma\tau)=\chi(\gamma)\psi(\gamma)^{\ell}\biggl(\frac{\vartheta(\gamma\tau)}{\vartheta(\tau)}\biggr)^{2k-1}
\rho_0(c\tau+d)f(\tau)
\]
and if $f$ is holomorphic at each cusp of $\Gamma_0(4N)$. 
It is well-known that the last condition at cusps are automatically 
satisfied for $n\geq 2$ by Koecher principle.

We denote by $M_{k-1/2,\rho_0}(\Gamma_0(4N),\chi\psi^{\ell})$ the space of 
all such forms. 
We write the condition at cusps more in detail. For any $g=\begin{pmatrix} a & b \\ c & d 
\end{pmatrix}\in Sp(n,\Z)$, we fix a branch of $\det(c\tau+d)^{1/2}$ and write 
\[
f|[g]=(\det(c\tau+d)^{1/2})^{1-2k}\rho_0(c\tau+d)^{-1}f(g\tau).
\]
Define a lattice $L_g$ of $Sym_n(\Q)$ by 
\[
L_g=\{s\in Sym_n(\Q);u(s)\in g^{-1}\Gamma_0(4N)g\}.
\]
Then for any $s\in L_g$, we have 
$(f|[g])(\tau+s)=(f|[g])(\tau)$, so we have 
\[
(f|[g])(\tau)=\sum_{T\in L_g^*}a^g(T)e(Tr(T\tau)).
\]
The condition at cusps means that $a^g(T)=0$ unless $T\geq 0$ for any $g\in Sp(n,\Z)$.
If $a^g(T)=0$ unless $T>0$ for any $g \in Sp(n,\Z)$, then we say that $f$ is a cusp form.
We denote by $S_{\det^{k-1/2}\rho_0}(\Gamma_0(N),\chi\psi^{\ell})$ 
the space of cusp forms. (This is equivalent to say that the obvious similar condition is 
satisfied for each $g\in Sp(n,\Q)$ since $Sp(n,\Q)=Sp(n,\Z)\cdot P_0(\Q)$.) 

Finally, we define the plus subspace. 
For $\ell\equiv k\bmod 2$ or $1 \bmod 2$, we put 
\begin{align*}
& M_{k-1/2,\rho_0}^+(\Gamma_0(4N),\chi\psi^{\ell})
  \\
& =\biggl\{h=\sum_{T\in Sym_n(\Z)^*}a(T)e(Tr(T\tau))\in M_{k-1/2,\rho_0}(\Gamma_0(4N),\chi\psi^{\ell});
\\ & \qquad c(T)=0 \text{ unless } T+(-1)^{k+\ell}r^t r\in 4L^* 
\text{ for some }r\in \Z^n\biggr\}
\end{align*}
where $L=Sym_n(\Z)$ and $L^*$ is the dual of $L$.
This space is called a plus subspace and denoted by $M_{k-1/2,\rho_0}^{+}(\Gamma_0(N),\chi\psi^{\ell})$.
This is a generalization of the definition in \cite{kohnen} for $n=1$ and 
in \cite{ibujacobi} and \cite{hayashida} for $n>1$, $N=1$.
 
\section{Generators of some discrete subgroups}
In this section, we study convenient subgroups of $\Gamma_0(N)$ or $\Gamma_0(4N)$
which generate the whole group. 
We put
\[
\Gamma^0(4)=\biggl\{g=\begin{pmatrix} a & b \\ c & d \end{pmatrix}\in Sp(n,\Z):b\equiv 0 \bmod 4
\biggr\}.
\]
For any $s \in Sym_n(\Q)$, we put 
\[
v(s)=\begin{pmatrix} 1_n & 0 \\ Ns & 1_n \end{pmatrix}.
\]
\begin{prop}\label{generators}
(i) The group $\Gamma_0(4N)$ is generated by $\Gamma_0(16N)$ and $v(4Ns)$.
Here $s$ runs over $Sym_n(\Z)$. \\
(ii) The group $\Gamma_0(N)\cap \Gamma^0(4)$ is generated by $\Gamma_0(4N)\cap \Gamma^0(4)$ and 
all $v(Ns)$ with $s\in Sym_n(\Z)$.\\
(iii) For any positive integer $N$, the group $\Gamma_0(N)$ is generated by 
$\Gamma_0(N)\cap \Gamma^0(4)$ and $u(s)$ ($s\in Sym_n(\Z)$).\\
(iv) The group $\Gamma_0(N)$ is generated by $\Gamma_0(4N)\cap \Gamma^0(4)$, 
$v(Ns)$ and $u(s)$. \\
\end{prop}

\begin{proof}
We prove (i) by showing  
\begin{equation}\label{4N}
\Gamma_0(4N)=\bigcup_{s\in Sym_n(\Z) \bmod 4}\Gamma_0(16N)v(4Ns)=
\bigcup_{s\in Sym_n(\Z)\bmod 4}v(4Ns)\Gamma_0(16N).
\end{equation}
If $M=\begin{pmatrix} a & b \\ 4Nc & d \end{pmatrix}\in \Gamma_0(4N)$,
then since this is in $SL(2n,\Z)$, we have $(\det(d),4N)=1$.
Since $4Nc^{t}d=4Nd^tc$, we have $d^{-1}c\in Sym_n(\Q)$.   
Since denominators of components of $d^{-1}$ is coprime to $4N$, there exists $s\in Sym_n(\Z)$ such that 
$d^{-1}c\equiv s \bmod 4$. So 
\[
M v(-4Ns)=\begin{pmatrix} a -4Nbs & b \\ 4N(c-ds) & d \end{pmatrix}\in \Gamma_0(16N).
\]
So we have $\Gamma_0(4N)\subset \bigcup_{s\in Sym_n(\Z)\bmod 4}\Gamma_0(16N)v(4Ns)$.
The right-hand side is obviously contained in the left-hand side.
Taking the inverse, we also have $\Gamma_0(4N)=\bigcup_{s\in Sym_n(\Z)\bmod 4}v(4Ns)\Gamma_0(16N)$.
Now we prove (ii). Put $t_2=\begin{pmatrix} 2\cdot 1_n & 0 \\ 0 & 2^{-1} 1_n\end{pmatrix}$. Then we have 
$t_2\Gamma_0(4N)t_2^{-1}=\Gamma_0(N)\cap \Gamma^0(4)$, $t_2\Gamma_0(16N)t_2^{-1}=
\Gamma_0(4N)\cap \Gamma^0(4)$, and 
$t_2v(4Ns)t_2^{-1}=v(Ns)$. So \eqref{4N} means (i).
We prove (iii).
First, we assume that $N$ is even. 
Then for $M=\begin{pmatrix} a & b \\ Nc & d\end{pmatrix}$. 
we have $ad^t-Nbc^t=1_n$, So $\det(a)$ is odd. Since $ab^t=ba^t$, there exists $s \in Sym_n(\Z)$
such that $a^{-1}b\equiv s \bmod 4$. Then we have 
\[
M u(-s)=\begin{pmatrix} a & -as+b \\ Nc & -Ncs+d \end{pmatrix}\in \Gamma_0(N)\cap \Gamma^0(4).
\]
So $\Gamma_0(N)$ is generated by $u(s)$ ($s\in Sym_n(\Z)$) and $\Gamma_0(N)\cap \Gamma^0(4)$. 
Next we assume that $N$ is odd. We put 
\[
\Gamma=\langle \Gamma_0(N)\cap \Gamma^0(4), u(L)\rangle,
\]
where $u(L)$ is the group consisting of $u(s)$ for all $s\in L=Sym_n(\Z)$.
By writing the principal congruence subgroup of level $4N$ as 
$\Gamma(4N)=\{g\in Sp(n,\Z);g\equiv 1_{2n}\bmod N\}$, 
it is well known that 
\[
Sp(n,\Z)/\Gamma(4N)\cong Sp(n,\Z/4N)\cong Sp(n,\Z/4\Z)\times Sp(n,\Z.N\Z).
\]
Since $\Gamma(4N)\subset \Gamma_0(N)\cap \Gamma^0(4)\subset \Gamma$, 
it is enough to show that $\Gamma_0(N)\equiv \Gamma \bmod 4N$.
Since $N$ is odd, we have 
$\Gamma_0(N) \bmod 4 =Sp(n,\Z)\bmod 4$.
It is well known that 
$Sp(n,\Z)$ is generated by $v(s)$, $t(U)$, $u(s)$ with $U\in GL_n(\Z)$ and 
$s\in L=Sym_n(\Z)$. We have $v(s)\equiv v(Ns_1) \bmod 4$ for some $s_1\in L$. 
So we have $\Gamma_0(N)\equiv \Gamma \bmod 4$. 
On the other hand, it is obvious that $\Gamma_0(N) \bmod N$ is generated by 
$\Gamma_0(N)\cap \Gamma^0(4)$ and $u(s)\bmod N$.
So we have $\Gamma\equiv \Gamma_0(N)\bmod 4N$ and we proved (ii).
The claim (iv) are reduced to (ii) and (iii).
\end{proof}

\section{Transformantion formulas of theta series}
We quote necessary transformation formulas from \cite{andrianov}. 
For a $m\times m$ real symmetric positive definite matrix $Q$, 
a matrix $\Omega=(W,W')\in M_{m,n}(\C)\times M_{m,n}(\C)$, and $\tau\in \fH_n$, we define
\begin{multline*}
\theta(\tau, Q;(W,W'))=\theta(\tau,Q;\Omega)
\\ =
\sum_{T\in M_{m,n}(\Z)}e\biggl(Tr\biggl(\frac{1}{2}Q[T-W']\tau+T^tQW-\frac{1}{2}W^tQW'\biggr)
\biggr),
\end{multline*}
where we put $Q[T-W]=(T-W)^tQ(T-W)$. 
Assume that $Q$ is also an even integral, that is, an integral matrix such that the diagonal 
components are in $2\Z$. Assume also that $m$ is even and the level of $Q$
(the least positive integer $F$ such that $FQ^{-1}$ is even integral) is $N$. 
Then we have
\begin{prop}[\cite{andrianov} Theorem 1.3.13, 1,4,10, \cite{andrianovmaloletkin} ]\label{transformation} 
For $M=\begin{pmatrix} a & b \\ c & d \end{pmatrix} \in \Gamma_0(N)$, we have 
\[
\det(c\tau+d)^{-m/2}\theta(M\tau,Q,\Omega M^t)=\chi_{Q}(M)\theta(\tau,Q,\Omega),
\]
where 
\[
\chi_{Q}(M)=\left(\frac{(-1)^{m/2}\det(Q)}{\det(D)}\right).
\]
\end{prop}

By using Proposition \ref{transformation}, we give a
following  transformation formula 

\begin{lemma}\label{transvar}
For $M=\begin{pmatrix} a & 4b \\ 4c & d\end{pmatrix}
\in \Gamma_0(4)\cap \Gamma^0(4)$, we have 
\[
\vartheta_{\nu d^t}(M\tau,z(4c\tau+d)^{-1})
=
\frac{\vartheta(M\tau)}{\vartheta(\tau)}e(z(4c\tau+d)^{-1}4cz^t)\vartheta_{\nu}(\tau,z).
\]
\end{lemma}

\begin{proof}
The claim of Lemma \ref{transvar} is 
written in \cite{yokoi} Proposition 2.3, 
but we give here an alternative proof. 
For each $\nu\in (\Z/2\Z)^n$, we put 
\[
f_{\nu}(\tau,z)=\vartheta(\tau)\vartheta_{\nu}(\tau,z).
\]
We reduce the formula in Lemma as a formula between
$f_{\nu}(\tau,z)$ and $f_{\nu}(M\tau,z(c\tau+d)^{-1})$.
We put 
\begin{align*}
& Q=\begin{pmatrix} 2 & 0 \\ 0 & 2 \end{pmatrix},\quad 
\Omega=(W,W'), \text{ where }
\\ & W=\begin{pmatrix} 0 \\ z \end{pmatrix}\in M_{2,n}(\C), \quad W'=\begin{pmatrix} 0 \\ -\frac{\nu}{2}\end{pmatrix}\in M_{2,n}(\Q).
\end{align*}
In the summation of $\theta(\tau,Q,\Omega)$, $T$ runs over $\begin{pmatrix} p_1 \\ p_2 \end{pmatrix} \in M_{2,n}(\Z).$ Then we can show directly from the definition that 
\[
\theta(\tau,Q,\Omega)=\vartheta(\tau)\vartheta_{\nu}(\tau,z)e(-\frac{\nu z^t}{2}).
\]
We also note the following relation.
\begin{equation}\label{keyrelation}
a-(M\tau)c=((c\tau+d)^{t})^{-1}.
\end{equation}
Indeed, we have $(M\tau)^t=M\tau$, so 
\[
a-(M\tau)c=((c\tau+d)^{t})^{-1}\bigl((\tau c^t+d^t)a-(\tau a^t+b^t)c\bigr).
\]
Then by $a^tc=c^ta$ and $d^ta-b^tc=1_n$, we have \eqref{keyrelation}.
We also note that $e(Tr(p_2^t\nu b^t))=1$ since $Tr(p_2^t\nu b^t)$ is an integer.
Using these, by a little bit complicated but straightforward calculation from definition, 
we can show  
\begin{align*}
& \theta(M\tau,Q,\Omega M^t)
\\ & =f_{\nu d^t}(M\tau,z(c\tau+d)^{-1})e(-z(c\tau+d)^{-1}cz^t)e\left(-\frac{\nu d^tb\nu^t}{4}\right)e\left(\frac{-\nu z^t}{2}\right).
\end{align*}
The level of the above $Q$ is $4$. So for $M\in \Gamma_0(4)$, by Proposition \ref{transformation}, 
we have 
\begin{align*}
& f_{\nu d^t}(M\tau,z(c\tau+d)^{-1})
\\ & =\det(c\tau+d)e(z(c\tau+d)^{-1}cz^t)
\psi(M)e\left(\frac{\nu d^tb\nu^t}{4}\right)f_{\nu}(\tau,z).
\end{align*}
We have $\det(c\tau+d)=(\frac{\vartheta(M\tau)}{\vartheta(\tau)})^2\psi(M)$ for  
$M\in \Gamma_0(4)$, and $e(-\nu d^tb\nu^t/4)=1$ for 
$M\in \Gamma^0(4)$, so Lemma is proved.
\end{proof}
We give several more relations that we will use later.
The following lemma is the same as 
\cite{ibujacobi} Corollary 2.3, noting that 
\[
\det(s\tau+1_n)=\det(4s(\tau/4)+1_n)=\left(\frac{\vartheta(v(4s)(\tau/4))}{\vartheta(\tau/4)} \right)^2
=(\frac{\vartheta(\frac{v(s)\tau}{4})}{\vartheta(\tau/4)})^2
\]
(but the last $h(\tau/4)$ in \cite{ibujacobi} Corollary 2.3 is a typo for $\vartheta(\tau/4)$).

\begin{lemma}[\cite{ibujacobi} Corollary 2.3]\label{ibucoro23}
\begin{multline*}
\vartheta_{\mu}(v(s)(\tau,z))\\
=2^{-n}\frac{\vartheta(\frac{v(s)\tau}{4})}{\vartheta(\tau/4)}
e(z(s\tau+1_n)^{-1}sz)
\sum_{\nu,\kappa}e(-\frac{\nu \mu^t}{2})e(-\frac{\nu s\nu^t}{4})e(\frac{\kappa \nu^t}{2})
\vartheta_{\kappa}(\tau,z).
\end{multline*}
\end{lemma}

\begin{lemma}\label{vardiv4}
For $s_1$, $s_2 \in L_n$, we have 
\begin{multline}
\vartheta(\frac{v(s_2)\tau+s_1}{4})
\\= 
2^{-n}\frac{\vartheta(\frac{v(s_2)\tau}{4})}
{\vartheta(\frac{\tau}{4})}
\sum_{\mu,\nu,\kappa\in (\Z/2\Z)^n}
e(\frac{\mu s_1\mu^t}{4})e(-\frac{\nu\mu^t}{2})
e(-\frac{\nu s_2\nu^t}{4})e(\frac{\kappa \nu^t}{2})\vartheta_{\kappa}(\tau).
\end{multline}
\end{lemma}
\begin{proof}
By definition, we have 
\[
\vartheta(\frac{\tau+s_1}{4})=\sum_{p\in (\Z/2\Z)^n}
e(p(\frac{\tau+s_1}{4})p^t).
\]
Here dividing $p$ into the union of $2p_1+\mu$ where $\mu \in (\Z/2\mu)^n$ and $p_1\in \Z$, this is equal to 
\[
\sum_{\mu\in (\Z/2\Z)^{n}}e(\frac{\mu s_1\mu^t}{4})\vartheta_{\mu}(\tau).
\]
So we have 
\[
\vartheta(\frac{v(s_2)\tau+s_1}{4})=\sum_{\mu\in (\Z/2\Z)^n}e(\frac{\mu s_1\mu^t}{4})\vartheta_{\mu}(v(s_2)\tau).
\]
Now in Lemma \ref{ibucoro23}, 
we put $z=0$, $s=s_2$.  Multiply  
$e(\frac{1}{4}\mu s_1\mu^t)$ both sides and sum up over 
$\mu\in (\Z/2\Z)^n$. Then the left-hand side becomes
$\vartheta(\frac{v(s_2)\tau+s_1}{4})$ 
and the right-hand side becomes as in Lemma  
\ref{vardiv4}.
\end{proof}
We denote by $\Delta$ the set of all diagonal matrices 
whose diagonal components are $0$ or $1$.
For a symmetric matrix $s_1$, we denote by $(s_1)_0$, the vector consisting of the diagonal components of $s_1$.     
\begin{lemma}[\cite{ibujacobi} p.120]\label{div4}
For $s\in L_n$, $s_1\in \Delta$, we have 
\[
\vartheta(\frac{v(s)\tau+2s_1}{4})
=
e(-\frac{(s_1)_0 s(s_1)_0^t}{4})
\frac{\vartheta(\frac{v(s)\tau}{4})}{\vartheta(\frac{\tau}{4})}\vartheta(\frac{\tau+2s_1}{4}).
\]
\end{lemma}
\begin{proof}
This is in \cite{ibujacobi}, but we repeat it for readers' convenience.
Writing $\lambda=(s_1)_0$, we have 
$e(\frac{\mu(2s_1)\mu^t}{4})=e(\frac{\lambda \mu^t}{2})$. 
So by using Lemma \ref{vardiv4}, 
we have  
\begin{equation*}
\vartheta(\frac{v(s)\tau+2s_1}{4})
 =2^{-n}\frac{\vartheta(\frac{v(s)\tau}{4})}{\vartheta(\frac{\tau}{4})}
\sum_{\mu,\nu,\kappa}e(\frac{(\lambda-\nu)\mu^t}{2})
e(-\frac{\nu s \nu^t}{4})e(\frac{\kappa \nu^t}{2})\vartheta_{\kappa}(\tau).
\end{equation*}
Since $\sum_{\mu}e(\frac{(\lambda-\nu)mu^t}{2})=0$ if 
$\lambda\not\equiv \nu \bmod 2$ and $2^n$ if 
$\lambda\equiv \nu\bmod 2$, and 
$\sum_{\kappa}e(\frac{\kappa \lambda^t}{2})\vartheta_{\kappa}(\tau)=\vartheta(\frac{\tau+2s_1}{4})$, 
we prove the lemma.
\end{proof}
\begin{lemma}\label{transvar4}
Let $M_0\in \Gamma_0(16)$ and put $M=t_2M_0t_2^{-1}$.
Then $M\in \Gamma_0(4)\cap \Gamma^0(4)$ and 
we have 
\[
\frac{\vartheta(M(4\tau))}{\vartheta(4\tau)}
=
\frac{\vartheta(4M_0(\tau))}{\vartheta(4\tau)}
=
\frac{\vartheta(M_0\tau)}{\vartheta(\tau)}.
\]
\end{lemma}
\begin{proof}
In the definition of $\theta(\tau,Q,\Omega)$, put 
$Q=\begin{pmatrix} 8 & 0 \\ 0 & 2\end{pmatrix}$
and $\Omega=0$. 
Then by definition, we have 
\[
\theta(\tau,Q,0)=\vartheta(4\tau)\vartheta(\tau).
\]
The level of $Q$ is $16$ and we have $\chi_Q(M_0)=
\left(\frac{-1}{\det(D)}\right)$ for $M_0=\begin{pmatrix} a & b \\ 16c & d \end{pmatrix}\in \Gamma_0(16)$. So by Proposition \ref{transformation}, we have 
\[
\vartheta(4M_0\tau)\vartheta(M_0\tau)
=\psi(M_0)\vartheta(4\tau)\vartheta(\tau)\det(16c\tau+d).
\]
On the other hand, we have 
\[
\det(16c\tau+d)=\frac{\vartheta(M_0\tau)^2}{\vartheta(\tau)^2}\psi(M_0).
\]
Combining these relations, we have Lemma.
\end{proof}
  
\section{A bijective correspondence}
We consider $F(\tau,z)\in J_{k,\rho_0,*}(\Gamma_0(N),\chi)$ for $*$ is holo or skew.
Put 
\[
F=\sum_{\nu\in (\Z/2Z)^n}b_{\nu}(\tau)\vartheta_{\nu}(\tau,z).
\]
We note that $b_{\nu}(\tau)$ are $V$-valued functions.
We define $c_{\nu}(\tau)=b_{\nu}(\tau)$ when $F$ is holomorphic and 
$c_{\nu}(\tau)=\overline{b_{\nu}(\tau)}$ when $F$ is skew-holomorphic. 
For each case, we define a map $\sigma_1$ of from $J_{k,\rho_0,*}(\Gamma_0(N),\chi)$ to a 
$V$-valued holomorphic function on $\fH_n$ by
\[
\sigma_1(F)=\sum_{\nu\in (\Z/2\Z)^n}c_{\nu}(4\tau).
\]
Here $\overline{b_{\nu}(\tau)}$ is close to $b_{\nu}(-\bar{\tau})$, and using the latter, 
we define a similar map $\sigma$ as follows. 
When $F$ is holomorphic, we put $\sigma=\sigma_1$. 
When $F$ is skew-holomorphic, we define $\sigma$ by 
\[
\sigma(F)=\sum_{\nu \in (\Z/2\Z)^n}b_{\nu}(-4\bar{\tau}).
\]
This is the usual definition of the bijection used in \cite{hayashida}. 
But the difference is not essential.
In the skew-holomorphic case,  
$\sigma_1(F)$ is obtained just by changing the Fourier coefficient of 
$\sigma(F)$ by the complex conjugate. 
The map $\sigma$ is more natural for Hecke theory 
since we would like to treat the same Fourier coefficients when we prove the Hecke equivariance in 
section 7. 
So we formulate the theorem of bijection below 
by $\sigma$, 
but $\sigma_1$ is simpler for explanation,  
so we mainly use $\sigma_1$ in the proofs of this section.

\begin{theorem}\label{bijection}
The above defined map $\sigma$ gives following linear bijections.
\begin{align*}
& J_{k,\rho_0,holo}(\Gamma_0(N),\chi)\cong M^+_{k-1/2,\rho_0}(\Gamma_0(4N),\chi \psi^k), \\ 
& J_{k,\rho_0,skew}(\Gamma_0(N),\chi)\cong M^+_{k-1/2,\rho_0}(\Gamma_0(4N),\chi\psi^{k-1}).
\end{align*}
If $F$ is a cusp form, then $\sigma(F)$ is also a cusp form and vice versa.
\end{theorem}

We may justify to use $\sigma_1$ in the proofs instead of $\sigma$ by seeing the following proposition.

\begin{prop}
As before, we assume that $\rho_0$ is defined over $\Q$. 
For $f(\tau) \in M_{k-1/2,\rho_0}^+(\Gamma_0(4N),\chi\psi^{\ell})$, define
an operator $T$ by 
$T(f)=\overline{f(-\bar{\tau})}$. Then 
$T$ induces an isomorphism
\[
M_{k-1/2,\rho_0}^{+}(\Gamma_0(4N),\chi\psi^{\ell})
\cong M_{k-1/2,\rho_0}^{+}(\Gamma_0(4N),\bar{\chi}\psi^{\ell}).
\]
\end{prop}

\begin{proof}
If we write the Fourier expansion of $f$ as 
$f(\tau)=\sum_{T}c(T)e(Tr(T\tau))$, then $T(f)=\overline{f(-\bar{\tau})}=\sum_{T}\overline{c(T)}e(Tr(T\tau))$.
So $T$ means an operator to change the Fourier coefficients to 
their complex conjugation. Of course $T(f)$ is also holomorphic. 
For $M =\begin{pmatrix} a & b \\ c & d \end{pmatrix} \in \Gamma_0(4N)$, 
we write 
\[
f|[M]=\left(\frac{\vartheta(M\tau)}{\vartheta(\tau)}\right)^{1-2k}
\rho_0(c\tau+d)^{-1}f(M\tau).
\]
For $f\in M_{k-1/2,\rho_0}^{+}(\Gamma_0(4N),\chi\psi^{\ell})$, by definition, 
we have $f|[M]=\chi(M)\psi^{\ell}(M)f$. 
So, we have  $\overline{\chi(M)}\psi^{\ell}(M)T(f)=T(f|[M])$.
By  definition of $T$, we have 
\[
T(f|[M]) = \overline{\left(\frac{\vartheta(M(-\bar{\tau})}{\vartheta(-\bar{\tau})}\right)}
\overline{\rho_0(-c\bar{\tau}+d)}\overline{f(M(-\bar{\tau}))}.
\]
Here we have 
\[
M(\overline{-\tau})=-(a\bar{\tau}-b)(-c\bar{\tau}+d)^{-1}.
\]
If we put $M'=\begin{pmatrix} a & -b \\ -c & d \end{pmatrix}$, we have
$M(-\overline{\tau})=-\overline{M'\tau}$. 
Since $\overline{e(-\bar{\tau})}=e(\tau)$, we have 
\[
\overline{\vartheta(-\bar{\tau})}=\vartheta(\tau), 
\qquad 
\overline{\vartheta(M(\overline{-\tau}))}=\vartheta(M'\tau).
\]
By the choice of a basis of $\rho_0$, we have 
\[
\overline{\rho_0(-c\bar{\tau}+d)}=\rho_0(-c\tau+d).
\]
So we have $T(f|[M])=T(f)|[M']$. 
Here since the $d$-parts are the same for $M$ and $M'$,
we have $\chi(M)=\chi(M')$ and $\psi(M')=\psi(M)$. 
So we have 
\[
T(f)|[M']=\overline{\chi(M')}\psi(M')^{\ell}T(f)
\]
for all $M' \in \Gamma_0(4N)$. So we have 
$T(f)\in M_{k-1/2,\rho_0}(\Gamma_0(4N),\bar{\chi}\psi^{\ell})$.  
Since the plus condition on the Fourier coefficients are the same, 
$T(f)$ also belongs to the plus subspace. 
\end{proof}

We prove Theorem \ref{bijection} by showing the corresponding claim for $\sigma_1$. We will see 
the invariance of $\sigma_1(F)$ 
under the action of each generator appearing in 
Proposition \ref{generators}
for $F\in J_{k,\rho_0,*}(\Gamma_0(N),\chi)$ where $*=holo$ or $skew$.

\subsection{Invariance under $\Gamma_0(16N)$}
First, we consider the case $M \in \Gamma_0(4N)\cap \Gamma^0(4)$. 
For $*=holo$ or $skew$, by definition we have 
\begin{multline*}
F|_{det^k\rho_0.*}[M]
\\ =e(-z(c\tau+d)^{-1}cz^t)J_{k,\rho_0,*}(M,\tau)^{-1}\sum_{\nu\in (\Z/2\Z)^n}
b_{\nu}(M\tau)
\vartheta_{\nu}(M\tau,z(c\tau+d)^{-1})
\end{multline*}
For a fixed $k$ and $\rho_0$, we
sometimes write $F|_{\det^k\rho_0.*}[M]$ as 
$F|_{*}[M]$ for $*=holo$ or $skew$.
Applying Lemma \ref{transvar}, we have 
\[
F|_{*}[M]=\sum_{\nu}b_{\nu}(M\tau)J_{k,\rho_0,*}(M,\tau)^{-1}\frac{\vartheta(\tau)}{\vartheta(M\tau)}
\vartheta_{\nu (d^t)^{-1}}(\tau,z).
\]
Since $(\Z/2\Z)^n(d^t)^{-1}=(\Z/2\Z)^n$, we have 
\[
\sigma_1(F|_{holo}[M])=
J_{k,\rho_0,holo}(M,4\tau)^{-1}\frac{\vartheta(M(4\tau))}{\vartheta(4\tau)}
\sum_{\nu}c_{\nu}(M(4\tau)).
\]

Now we have $t_2\Gamma_0(16N)t_2^{-1}=\Gamma_0(4N)\cap \Gamma^0(4)$
for $t_2=\begin{pmatrix} 2\cdot 1_n & 0 \\ 0 & 2^{-1} 1_n \end{pmatrix}$. 
For $M=\begin{pmatrix} a & 4b \\ 4Nc & d \end{pmatrix}\in \Gamma_0(4N)\cap \Gamma^0(4)$, 
we put 
$M_0=t_2^{-1}Mt_2^{-1}=\begin{pmatrix} a & b \\ 16Nc & d \end{pmatrix}$. 
Then we have $M(4\tau)=4M_0\tau$.
By Lemma \ref{transvar4}, we have 
\begin{align*}
J_{k,\rho_0,holo}(M,4\tau)^{-1}
\frac{\vartheta(M(4\tau))}{\vartheta(4\tau)}
& = 
\det(16Nc\tau+d)^{-k}\frac{\vartheta(M_0\tau)}{\vartheta(\tau)}\rho_0(16Nc\tau+d)^{-1}
\\
& = \left(\frac{\vartheta(M_0\tau)}{\vartheta(\tau)}\right)^{1-2k}\psi(M_0)^k\rho_0(16Nc\tau+d)^{-1}.
\end{align*}
Since $F|_{holo}[M]=\chi(M)F$ and $\chi(M)=\chi(M_0)$, we have 
\[
\sigma_1(F)|_{k-1/2,\rho_0}|[M_0]=\chi(M_0)\sigma(F).
\]
Since $b_{\nu}(4\tau)=\sum_{T\in L_n^*}b_{\nu}(T)e(Tr((4T-\nu^t\nu)\tau))$, 
the function $\sigma_1(F)$ satisfies the plus subspace condition. 

Now we have 
\[
|\det(16cN\tau+d)|=\frac{\vartheta(M_0\tau)}{\vartheta(\tau)}\overline{\left(\frac{\vartheta(M_0\tau)}{\vartheta(\tau)}\right)},
\]
so, similarly to the holomorphic case, by Lemma \ref{transvar4}, we have
\[
J_{k,skew}(M,4\tau)=
\overline{\left(\frac{\vartheta(M_0\tau)}{\vartheta(\tau)}\right)}^{2k-1}\psi(M_0)^{k-1}
\left(\frac{\vartheta(M_0\tau)}{\vartheta(\tau)}\right).
\]
Hence, by Lemma \ref{transvar}, we have 
\begin{align*}
\sigma_1(F|_{skew}|[M])
& =
\left(\frac{\vartheta(M_0\tau)}{\vartheta(\tau)}\right)^{1-2k}\psi(M_0)^{1-k}
\rho_0(16Nc\tau+d)^{-1}\sum_{\nu}c_{\nu}(4M_0\tau).
\end{align*}
Since $\sigma_1(F|_{skew}[M])=\overline{\chi(M)}\sigma_1(F)$,  we have 
\[
\sigma_1(F)|_{k-1/2,\rho_0}|[M_0]=\overline{\chi(M_0)}\psi(M_0)^{k-1}\sigma_1(F)
\]
and $\sigma_1(F)$ satisfies automorphy under $\Gamma_0(16N)$. 
Since
\[
c_{\nu}(4\tau)=\overline{b_{\nu}(4\tau)}=\sum_{T\in L_n^*}
\overline{b_{\nu}(T)}
e(-Tr((4T-\nu^t\nu)\tau)),
\]
the image satisfies also the plus subspace condition for the Fourier 
expansion.

\subsection{Invariance under $v(4Ns)$}
We use the following Lemma.
\begin{lemma}[\cite{ibujacobi} Corollart 2.3]\label{vtrans}
For any $s \in Sym_n(\Z)$, we hve 
\begin{align*}
&\vartheta(\frac{v(s)\tau}{4})\vartheta_{\nu}(v(s)\tau,z(s\tau+1)^{-1})
=  2^{-n}\det(s\tau+1_n)e(z(s\tau+1_n)^{-1}sz^t)\vartheta(\frac{\tau}{4})
\\ & \times \sum_{\nu,\kappa}e\left(-\frac{\nu^t \mu}{2}\right)e\left(-\frac{\nu s\nu^t}{2}\right)
e\left(\frac{\kappa^t \nu}{2}\right)\vartheta_{\kappa}(\tau,z).
\end{align*}
\end{lemma}
Assume that $F\in J_{k,\rho_0,*}(\Gamma_0(N),\chi)$. By definition, we have 
\[
F(v(Ns)(\tau,z)) =\sum_{\mu\in (\Z/2\Z)^n}b_{\mu}(v(Ns)\tau)\vartheta_{\mu}(v(Ns)(\tau,z)))
\]
and by Lemma \ref{transvar}, this is equal to 
\[
\frac{\vartheta(v(Ns)\tau)}{\vartheta(\tau)}
e(z(sN\tau+1_n)^{-1}sNz^t)\sum_{\mu\in (\Z/2\Z)^n}b_{\mu}(v(Ns)\tau)\vartheta_{\mu (d^t)^{-1}}(\tau,z)
\]
Since $F\in J_{k,\rho_0,*}(\Gamma_0(N),\chi)$, we have 
\[
F(v(Ns)(\tau,z))  =J_{k,\rho_0,*}(v(Ns),\tau)e(z(Ns\tau+1_n)^{-1}sNz^t)F(\tau,z).
\]
Here we replace $\tau$ by $4\tau$.
Since  
$\vartheta(v(sN)(4\tau))/\vartheta(4\tau)=\vartheta(v(4sN)\tau)/\vartheta(\tau)$
by Lemma \ref{transvar4}, 
and together with the fact that $v(Ns)(4\tau)=4(v(4Ns)\tau)$ and 
$\det((Ns)(4\tau)+1_n)=\det(4Ns\tau+1_n)$, we have 
\begin{multline}
J_{0}(v(4Ns),\tau)
\sum_{\mu}b_{\mu}(4\tau)
\\ =2^{-n}\sum_{\mu}b_{\mu}(4v(4Ns)\tau))
\sum_{\nu,\kappa\in (\Z/2\Z)^n}e\left(-\frac{\nu^t\mu}{2}\right)
e\left(-\frac{\nu^ts\nu}{2}\right)e\left(\frac{\kappa^t\nu}{2}\right).
\end{multline}
where we put 
\begin{align*}
J_0(v(Ns),4\tau) & =
\left(\frac{\vartheta(v(4sN)\tau)}{\vartheta(\tau)}\right)^{2k-1}\text{ if $F$ is holomorphic, } \\
J_0(v(Ns),4\tau) & =\overline{\left(
\frac{\vartheta(v(4Ns)\tau)}{\vartheta(\tau)}\right)}^{2k-1}
\text{ if $F$ is  skew-holomorphic}.
\end{align*}
Here for a fixed $\nu$, we have $\sum_{\kappa\in (\Z/2\Z)^n}e(\frac{\kappa^t\nu}{2})=0$ if 
$\nu\neq 0$, and $2^n$ is $\nu=0$. 
So, we have 
\[
\sum_{\mu}b_{\mu}(4v(4Ns)\tau)=J_0(v(4Ns),\tau)\sum_{\mu}b_{\mu}(4\tau),
\]
and this means 
\begin{equation}\label{invariancev}
\sigma_1(F)|_{k,\rho_0}[v(4Ns)]=\sigma_1(F).
\end{equation}
Thus, the automorphy with respect to $v(4Ns)$ is proved.
We write $\chi_1=\chi$ if $F$ is holomorphic and 
$\chi_1=\overline{\chi}$ if $F$ is skew-holomorphic. Then combining \eqref{invariancev}
with the invariance by $\Gamma_0(16N)$ and Proposition \ref{generators} (i), 
we see that $\sigma_1(F)\in M_{k-1/2,\rho_0,*}^+(\Gamma_0(4N),\overline{\chi}\psi^{\ell})$ 
as far as $\sigma(F)$ satisfies the conditions at cusps, 
where $\ell=k \bmod 2$ if $F$ is holomorphic and $\ell\equiv k-1\bmod 2$ if
$F$ is skew-holomorphic, .
The conditions at cusps will be checked in section \ref{section6.9}. 

\subsection{The map $\sigma_1$ is surjective}
For 
$h\in M_{k-1/2,\rho_0}^{+}(\Gamma_0(4N),\psi^{\ell})$, 
we have 
\[
h(\tau)=\sum_{T}a(T)e(Tr(N\tau))
\]
where $a(T)=0$ unless 
$T+(-1)^{k+\ell}\nu^\nu \equiv 0 \bmod 4L_n^*$ for some $\nu \in (\Z/2\Z)^n$.
For a fixed $h$, we put 
\[
h_{\nu}(\tau)=\sum_{T}a_{\nu}((-1)^{k+\ell}(4T-\nu^t\nu))
e(Tr((-1)^{k+\ell}(4T-\nu^t\nu)\tau/4).
\]
Then we have $h(\tau)=\sum_{\nu}h_{\nu}(4\tau)$.
For $s_1\in \Delta$, put $\nu=(s_1)_0$. Then we see 
$e(Tr((-1)^{k+\ell}\mu^t\mu(2s_1))/4)=e(\nu\mu^t/2)$, so we have 
\begin{equation}\label{htomu}
h(\frac{\tau+2s_1}{4})=\sum_{\mu\in (\Z/n\Z)^n}e(\frac{1}{2}\nu\mu^t)h_{\mu}(\tau).
\end{equation}
Multiplying this by $e(\nu\kappa^t/2)$ and taking 
the summation over $\nu \in (\Z/2\Z)^n$ and 
dividing by $2^n$, we have
\begin{equation}\label{htokappa}
h_{\kappa}(\tau)=2^{-n}\sum_{\nu\in (\Z/2\Z)^n}
e(\frac{\kappa \nu^t}{2})h(\frac{\tau+2s_1}{4})
=
2^{-n}\sum_{s_1\in \Delta}e(\frac{\kappa s_1\kappa^t}{2})h(\frac{\tau+2s_1}{4}).
\end{equation}

Now we fix $h\in M_{k-1/2,\rho_0}(\Gamma_0(4N),\chi\psi^{\ell})$. If $\ell=k$, we put 
$b_{\mu}(\tau)=h_{\mu}(\tau)$ and 
if $\ell=k-1$, we put $b_{\mu}(\tau)=\overline{h_{\mu}(\tau)}$. 
We put 
\[
\xi(h)=\sum_{\mu\in (\Z/2\Z)^n}b_{\mu}(\tau)
\vartheta_{\mu}(\tau,z).
\]
\begin{prop} 
Under the above notation, 
for any $M\in \Gamma_0(N)$, we have 
\[
\xi(h)|_{k,\rho_0,*}[M]=\chi(M)\xi(h),
\]
where $*=holo$ if $\ell=k$ and $*=skew$ if 
$\ell=k-1$.
\end{prop}
We will give a proof of this Proposition below.
We put $\chi_1=\chi$ if $\ell=k$ and $\chi_1=\overline{\chi}$ if
$\ell=k-1$. 
 
\subsection{Invariance of $\xi(h)$ under $X$}
If $X\in \cH_n(\Z)$, then $\vartheta(\tau,z)|[X]=\vartheta(\tau,z)$ so 
$\xi(h)|[X]=\xi(h)$ also. 
 
\subsection{Invariance of $\xi(h)$ under $u(s)$}
We have  
$\xi(h)|_{k,\rho_0,*}u(s)=
\xi(h)(\tau+s)$ by definition. 
Here 
\[
\xi(h)(\tau+s)=
\sum_{\nu}b_{\nu}(\tau+s)\vartheta_{\nu}(\tau+s,z)
=\sum_{\nu}b_{\nu}(\tau+s)e(\frac{\nu s\nu^t}{4})\vartheta_{\nu}(\tau,z).
\]
Here by the Fourier expansion of $h_{\mu}$, we see 
that 
\[
h_{\nu}(\tau+s)=e((-1)^{k+\ell+1}\frac{\nu s\nu^t}{4})h_{\nu}(\tau).
\]
So, we have $b_{\nu}(\tau+s)=e(-\frac{\nu s\nu^t}{4})b_{\nu}(\tau)$. So we prove  
$\xi(h)(\tau+s)=\xi(h)$. 

\subsection{Invariance under $t(U)$}
For $U\in GL_n(\Z)$, we put 
\[
t(U)=\begin{pmatrix} U & 0 \\ 0 & (U^t)^{-1}
\end{pmatrix}.
\]
Since $\det(U)=\pm 1$, we have $\psi(t(U))=\det(U)$. 
We have $\vartheta(U\tau U^t)=\vartheta(\tau)$, so by automorphy of $h$, we have 
\begin{equation}\label{autoh}
h(t(U)\tau)=\psi(\det(U))^{\ell}\chi_1(t(U))\rho_0(U^t)^{-1}h(\tau). 
\end{equation}
Writing the Fourier expansion of $h_{\mu}(\tau)$ as 
\[
h_{\mu}(\tau)=\sum_{T\in L_n^*}C(4T-\mu^t\mu))e((-1)^{k+\ell}(Tr(4T-\mu^t\mu)\tau/4)),
\]
we have 
\[
h(T(U)\tau)=\sum_{\mu}h_{\mu}(4t(U)\tau)=
\psi(\det(U))^{\ell}\bar{\chi}(t(U))\rho_0(U^t)^{-1}\sum_{\mu}h_{\mu}(4\tau).
\]
Replacing $T$ by $(U^t)^{-1}T(U^{-1})$ in the Fourier expansion, we have 
\begin{multline}\label{hmushiki}
h_{\mu U^{-1}}(4t(U)\tau)\\ =\sum_{T\in L_n^*}a_{\mu}((U^t)^{-1}(4N-\mu^t\mu)U^{-1})e(Tr((U^t)^{-1}(4T-\mu^t\mu)U^{-1})U\tau U^t))
\\ \\ = 
\sum_{T}a_{\mu}((U^t)^{-1}(4T-\mu^t\mu)U^{-1})e((-1)^{k+\ell}(4T-\mu^t\mu)\tau)).
\end{multline}
We have  
\[
h(\tau)=\sum_{\mu}h_{\mu U^{-1}}(4\tau)=\sum_{\mu}a_{\mu}(4T-\mu^t\mu)e((-1)^{k+\ell}((4T-\mu^\mu)\tau))
\]
Using the relation \eqref{autoh} and comparing the Fourier coefficient with \eqref{hmushiki} , we have 
\begin{multline*}
\chi_1(\det(U)^{-1})\psi(\det(U))^{\ell}\rho_0(U^t)^{-1}a_{\mu}(4N-\mu-t\mu)
\\ =a_{\mu}((U^t)^{-1}(4T-\mu^t\mu)U^{-1}).
\end{multline*}
So, we have 
\[
h_{\mu U^{-1}}(t(U)\tau)=\det(U)^{\ell}\chi_1(\det(U)^{-1})h_{\mu}(\tau).
\]
Hence we have 
\begin{align*}
\xi(h)(t(U)\tau)& =\sum_{\mu}h_{\mu}(t(U)\tau)\vartheta_{\mu}(U\tau U^t,zU^t)
\\ & =\sum_{\mu}\det(U)^{\ell}\chi(t(U))h_{\mu U}(\tau)\vartheta_{\mu U}(\tau,z)
\\ & =\chi(t(U))J_{k,\rho_0,*}(t(U),\tau)\xi(h).
\end{align*}

\subsection{Invariance of $\xi(h)$ under the action of $\Gamma_0(4N)\cap \Gamma^0(4)$}
For $M=\begin{pmatrix} a & 4b \\ 4c & d \end{pmatrix}
\in \Gamma_0(4N)\cap \Gamma^0(4)$, 
$\det(a)$ is odd. It is well-known that 
the natural mapping $GL_n(\Z)\rightarrow GL_n(\Z/4\Z)$ is surjective (since both determiants are $\pm 1 \bmod 4$), 
so multiplying $t(U)$ to $M$, we may assume that 
$a\equiv 1_n \bmod 4$. 
Since $ad^t-16bc^t=1_n$, we have $ad^t\equiv1_n\bmod 16$, so we also have $d \equiv 1 \bmod 4$. 
Now we put 
\begin{align*}
M_1 & =\begin{pmatrix} 2^{-1} & s_1 \\ 0 & 2 \end{pmatrix}
M\begin{pmatrix} 2^{-1} & s_1 \\ 0 & 2 \end{pmatrix}^{-1}
\\ &  =
\begin{pmatrix}
a+8Ns_1c & (s_1d-as_1)/2+b-4bs_1cs \\
16Nc & d-8Ncs_1
\end{pmatrix}.
\end{align*}
Since $s_1d-as_1 \bmod 4=s_1-s_1=0$, we have 
$M_1\in \Gamma_0(16N)$. 
We also have 
\[
\frac{M\tau+2s_1}{4}=M_1\left(\frac{\tau+2s_1}{4}\right).
\]
Here we have 
\[
16Nc\times \left(\frac{\tau+2s_1}{4}\right)+d-8Ncs_1=4Nc\tau+d
\]
By \eqref{htokappa}, we have  
\begin{align*}
h_{\nu}(M\tau) = & 2^{-n}\sum_{s_1\in \Delta}e(\frac{\nu s_1\nu^t}{2})h(M_1(\frac{\tau+2s_1}{4}))
\\
= & 
\left(\frac{\vartheta(M_1(\frac{\tau+2s_1}{4})}
{\vartheta(\frac{\tau+2s_1}{4})}\right)^{2k-1}
\chi_1(M_1)\psi(M_1)^{\ell}\rho_0(4Nc\tau+d)
\\ & \times 2^{-n}\sum_{s_1\in \Delta}e(\frac{\nu s_1\nu^t}{2})h(\frac{\tau+2s_1}{4}).
\end{align*}
Since $M_1\in \Gamma_0(16N)$ and $M\in \Gamma_0(4N)$, 
by Lemma \ref{transvar4}, we have 
\[
\frac{\vartheta(M_1(\frac{\tau+2s_1}{4}))}
{\vartheta(\frac{\tau+2s_1}{4})}
=\frac{\vartheta(4M_1(\frac{\tau+2s_1}{4}))}
{\vartheta(\tau+2s_1)}
=
\frac{\vartheta(M\tau+2s_1)}{\vartheta(\tau+2s_1)}
=
\frac{\vartheta(M\tau)}{\vartheta(\tau)}.
\]
So, by \eqref{htokappa}, we have 
\[
h_{\nu}(M\tau)=\left(\frac{\vartheta(M\tau)}{\vartheta(\tau)}\right)^{2k-1}\chi_1(M)\psi(M)^{\ell}
\rho_0(4cN\tau+d))h_{\nu}(\tau).
\]
Then by $b_{\nu}(\tau)=h_{\nu}(\tau)$ for $\ell=k$
and $b_{\nu}(\tau)=\overline{h_{\nu}(\tau)}$ for $\ell=k-1$.
Here we have 
\[
\left(\frac{\vartheta(M\tau)}{\vartheta(\tau)}\right)^{2k-2}\psi(M)^{k-1}=\det(4cN\tau+d)^{k-1}
\]
and 
\[
|\det(4cN\tau+d)|=
\left(\frac{\vartheta(M\tau)}{\vartheta(\tau)}\right)
\overline{\left(\frac{\vartheta(M\tau)}{\vartheta(\tau)}\right)}.
\]
So, for $\ell=k$, by Lemma \ref{transvar}, we have 
\begin{multline*}
\sum_{\nu}h_{\nu}(M\tau)\vartheta_{\nu}(M(\tau,z))
\\ =
\chi(M)\det(4cN\tau+d)^{k}\rho_0(4cN+d)\sum_{\nu}h_{\nu}(\tau)
\vartheta_{\nu}(\tau,z),
\end{multline*}
so, we have 
$\xi(h)|_{j,\rho_0,holo}[M]=\chi(M)\xi(h)$.
When $\ell=k-1$, then we have 
\[
\overline{\det(4cN\tau+d)}^{k-1}|\det(4cN\tau+d)|=\overline{\left(\frac{\vartheta(M\tau)}{\vartheta(\tau)}\right)}^{2k-1}\psi(M)^{k-1}\frac{\vartheta(M\tau)}{\vartheta(\tau)}.
\]
So, we have 
\begin{align*}
& \sum_{\nu}\overline{h_{\nu}(M\tau)}\vartheta_{\nu}(M(\tau,z))
\\ & =
\chi(M)\sum_{\mu}
\overline{\left(\frac{\vartheta(M\tau)}{\vartheta(\tau)}\right)^{2k-1}}\psi(M)^{k-1}\overline{\rho_0(4cN\tau+d)}\overline{h_{\nu}(\tau)}
\\ & \qquad \times \frac{\vartheta(\tau)}{\vartheta(M\tau)}
\vartheta_{\nu}(M(\tau,z)).
\end{align*}
So, we have 
\[
\xi(h)|_{k,\rho_0,skew}[M]=\chi(M)\xi(h).
\]

\subsection{Invariance of $\xi(h)$ under $v(Ns)$}
For $v(Ns)$ and $s_1\in \Delta,$, we put 
\[
M_0=\begin{pmatrix} 1+2Ns_1s & -Ns_1ss_1 \\
4Ns & 1-2Nss_1 \end{pmatrix}=\begin{pmatrix} 2^{-1} & s_1 \\ 0 & 2 \end{pmatrix}
v(Ns)\begin{pmatrix} 2^{-1} & s_1 \\ 0 & 2 \end{pmatrix}^{-1}.
\]
Then we have $\frac{v(Ns)\tau+2s_1}{4}=M_0(\frac{\tau+2s_1}{4})$.
We have $4sN(\frac{\tau+2s_1}{4})+1-2Nss_1=Ns\tau+1_n$. 
We also note that $\chi(v(Ns))=\chi(M_0)=1$.
So, we have 
\begin{align*}
& h(\frac{v(Ns)\tau+2s_1}{4}) =h(M_0(\frac{\tau+2s_1}{4}))
\\ & =
\left(\frac{\vartheta(M_0(\frac{\tau+2s_1}{4})}{\vartheta((\tau+2s_1)/4)}\right)^{2k-1}
\psi(M_0)^{\ell}\rho_0(Ns\tau+1_n)h(\frac{\tau+2s_1}{4}).
\end{align*}
Here since $M_0\in \Gamma_0(4)$, we have 
\[
\det(Ns\tau+1_n)=\left(\frac{\vartheta(M_0(\frac{\tau+2s_1}{4}))}{\vartheta(\frac{\tau+2s_1}{4})}
\right)^2\psi(M_0).
\]
So, if $\ell=k$, we have 
\[
\left(\frac{\vartheta(M_0(\frac{\tau+2s_1}{4})}{\vartheta((\tau+2s_1)/4)}\right)^{2k}
\psi(M_0)^{k}=\det(Ns\tau+1_n)^k.
\]
In this case, we have
\begin{equation}\label{vsshiki1}
\det(Ns\tau+1_n)^k\rho_0(Ns\tau+1_n)h(\frac{\tau+2s_1}{4})
=
\frac{\vartheta(\frac{v(Ns)\tau+2s_1}{4})}{\vartheta(\frac{\tau+2s_1}{4})}h(\frac{v(Ns)\tau+2s_1}{4})
\end{equation}
In order to rewrite 
 $\vartheta((v(Ns)\tau+2s_1)/4)/\vartheta((\tau+2s_1)/2)$, 
 we apply Lemma \ref{div4}. Then we see the right-hand side of 
\eqref{vsshiki1} is equal to 
\[
e(-\frac{N(s_1)_0s(s_1)_0}{4})\frac{\vartheta(\frac{v(Ns)\tau}{4})}{\vartheta(\frac{\tau}{4})}h(\frac{v(Ns)\tau+2s_1}{4}).
\]
By \eqref{htokappa}, multiplying $e(\frac{1}{2}\kappa s_1\kappa)=e(\frac{\kappa (s_1)_0^t}{2})$, summing over $s_1\in \Delta$ writing $(s_1)_0=\nu$,
then dividing by $2^n$,  and also applying \eqref{htomu} on the right-hand side of \eqref{vsshiki1}, 
we have 
\begin{align*}
& \det(Ns\tau+1_n)^k\rho_0(Ns\tau+1_n)h_{\kappa}(\tau)=
\\ & =2^{-n}\frac{\vartheta(\frac{v(Ns)\tau}{4})}{\vartheta(\frac{\tau}{4})}
\sum_{\mu,\nu\in (\Z/2\Z)^n}e(\frac{\kappa \nu^t}{2})e(-\frac{\nu Ns\nu^t}{4})e(-\frac{\nu\mu^t}{2})
h_{\mu}(v(s)\tau).
\end{align*}
By Lemma \ref{ibucoro23} and the above equality, we have 
\begin{align*}
& \xi(h)(v(Ns)(\tau,z))=\sum_{\mu}h_{\mu}(v(s)\tau)\vartheta_{\mu}(v(sN)(\tau,z))
\\ & = e(z(Ns\tau+1)^{-1}Ns)z^t)\det(Ns\tau+1_n)\rho_0(Ns\tau+1_n)\xi(h)(\tau,z).
\end{align*}
Next assume that $\ell=k-1$.
Then since 
\[
|\det(sN\tau+1_n)|=\left(\frac{\vartheta(M_0(\frac{\tau+2s_1}{4}))}
{\vartheta(\frac{\tau+2s_1}{4})}\right)
\overline{\left(\frac{\vartheta(M_0(\frac{\tau+2s_1}{4})}{\vartheta(\frac{\tau+2s_1}{4})}\right)},
\]
we have 
\begin{align*}
&  \det(s\tau+1_n)^{k-1}|\det(s\tau+1_n)|
\\ & =
\left(\frac{\vartheta(M_0(\frac{\tau+2s_1}{4}))}{
\vartheta(\frac{\tau+2s_1}{4})}\right)^{2k-1}\psi(M_0)^{k-1}\overline{\left(\frac{\vartheta(M_0(\frac{\tau+2s_1}{4})}{\vartheta(\frac{\tau+2s_1}{4})}\right)}.
\end{align*}
So, we have 
\begin{align*}
h(\frac{v(Ns)+2s_1}{4})
& = \det(Ns\tau+1_n)^{k-1}|\det(Ns\tau+1_n)|
\\ & \quad \times \rho_0(Ns\tau+1_n)
h(\frac{\tau+2s_1}{4})
\overline{\left(\frac{\vartheta(\frac{v(Ns)\tau+2s_1}{4})}
{\vartheta(\frac{\tau+2s_1}{4})}\right)}.
\end{align*}
Here since $b_{\mu}(\tau)=\overline{h_{\mu}(\tau)}$, 
we should take the complex conjugation of the above equality. Then the rest of the proof is the same as in the case of $\ell=k$.
So, we have 
\[
\xi(h)|_{k,\rho_0,skew}[v(Ns)]=\xi(h).
\]
As a whole, by Proposition \ref{generators} (iv), we proved that $\xi(h)$ satisfies the automorphy of Jacobi forms under the action of $\Gamma_0(N)$. 

\subsection{Behaviour at cusps}\label{section6.9}
In this section, we show that $\sigma_1(F)$ is holomorphic at cusps if and only if 
$F$ satisfies the conditions at cusps. 
We also show $\sigma_1(F)$ is a cusp form if and only if $F$ is a cusp form.

By definition we have $\sigma_1(F)=\sum_{\nu\in (\Z/2\Z)^n}c_{\nu}(4\tau)$. 
For $g \in Sp(n,\Z)$, we put 
$J_0(g,\tau)=\det(c\tau+d)^{k-1/2}\rho_0(c\tau+d)$. 
Then what we want to see is the condition on cusps for 
\[
\sigma_1(F)|[g]=\sum_{\nu\in (\Z/2\Z)^n}J_0(g,\tau)^{-1}c_{\nu}(4g\tau).
\]
Here we have 
\[
4g\tau=t_2g\tau=g_0p
\]
for some $g_0\in Sp(n,\Z)$ and $p\in P_0(\Q)$. 
We have 
\[
J_0(t_2g,\tau)=2^{-n(k-1/2)}\rho_0(2\cdot 1_n)^{-1}J_0(g,\tau).
\]
Since $J_0(t_2g,\tau)^{-1}c_{\nu}(t_2g\tau)$ satisfies the condition at cusps
by Proposition \ref{cusprational},
$\sigma_1(F)|[g]$ also satisfies the condition at cusps.
It is also clear that $\sigma_1(F)$ is a cusp form if $F$ is a cusp form.
On the other hand, by definition we have 
$\xi(h)=\sum_{\nu}b_{\nu}(\tau)\vartheta_{\nu}(\tau,z)$ 
where $b_{\nu}(\tau)=h_{\nu}(\tau)$ or $\overline{h_{\nu}(\tau)}$.
By \eqref{htokappa}, $h_{\nu}(\tau)$ is described by $h(\frac{\tau+2s_1}{4})$.
For any $g \in Sp(n,\Q)$, if we put 
\[
g_1=\begin{pmatrix} 2^{-1} & s_1 \\ 0 & 2 \end{pmatrix}g
\begin{pmatrix} 2^{-1} & s_1 \\ 0 & 2\end{pmatrix}^{-1} \in Sp(n,\Z),
\]
then $\frac{g\tau+2s_1}{4}=g_1\left(\frac{\tau+2s_1}{4}\right)$.
This means that $h(\frac{g\tau+2s_2}{4})=h(g_1\frac{\tau+2s_1}{4})$.
By definition, we have $h_{\nu}|[g]=J_0(g,\tau)^{-1}h_{\nu}(g\tau)$. 
On the other hand, we have 
\[
c\frac{\tau+2s_1}{4}+(-2cs_1+d)=c\tau+d,
\]
so we have 
\begin{multline*}
J_0(g_1,\frac{\tau+2s_1}{4})^{-1}h(g\left(\frac{\tau+2s_1}{4}\right))
\\ =
\det(c\tau+d)^{-k+1/2}\rho_0(c\tau+d)^{-1}h(\frac{g\tau+2s_1}{4})
\end{multline*}
and this is proportional to $h_{\nu}|[g]$.
This satisfies the conditions at cusps, so $\xi(h)$ satisfies them also. 

Thus we proved Theorem \ref{bijection} completely.

\section{Hecke operators}
In this section, we will prove that the map $\sigma$ is equivariant 
with the action of Hecke operators. 
The action of Hecke operators on those forms is essentially local in nature, so
the proof is almost the same as in \cite{ibujacobi} and \cite{hayashida},
but the appearance of the representation $\rho_0$ and character are different,
so we repeat the proof.

\subsection{Hecke operators on Jacobi forms}
First, we define a Hecke operator on holomorphic or skew-holomorphic Jacobi forms.
We write 
\[
GSp^+(n,\R)=\{g\in GL_{2n}(\R); g^t Jg=n(g)J, n(g)\in \R^{\times}, n(g)>0\}.
\]
For any $g \in GSp^+(n,\R)$, we define $\hat{g}=n(g)^{-1/2}g$.
Then we have $\hat{g}\in Sp(n,\R)$. 
We define the action of $GSp^+(n,\R)$ on $\fH_n\times \C^n$ by 
the action of $\hat{g}$. That is, if $g=\begin{pmatrix} a & b \\ c & d \end{pmatrix}$,
we put 
\[
g(\tau,z)=((a\tau+b)(c\tau+d)^{-1}, n(g)^{1/2}z(c\tau+d)^{-1}).
\]
For any function $F$ on $\fH_n\times \C^n$, the 
group $\cH_n(\R)$ acts as before, and 
$GSp^+(n,\R)$ acts through $\hat{g}=n(g)^{-1/2}g$: 
\[
F|_{k,\rho_0,*}[g]
=
e(-z(c\tau+d)^{-1}cz^t)J_{k,\rho_0,*}(n(g)^{-1/2}g,\tau)^{-1}F(g(\tau,z)),
\]
where $*=holo$ or $skew$.

For any prime $p$ and integer $s$ with $0\leq s\leq n-1$, we put
\[
K_s(p^2)=\begin{pmatrix} 1_{n-s} & 0 & 0 & 0 \\ 0 & p1_s & 0 & 0 \\
0 & 0 & p^2 1_{n-s} & 0 \\ 0 & 0 & 0 & p1_{s}\end{pmatrix}.
\]
Writing $K_s(p^2)=\begin{pmatrix} U & 0 \\ 0 & V \end{pmatrix}$, 
for $M_i=\begin{pmatrix} a_i & b_i \\ Nc_i & d_i \end{pmatrix}\in \Gamma_0(N)$, 
we have 
\[
M_1K_s(p^2)M_2 = \begin{pmatrix} a_1Ud_2+b_1Cc_2 & a_1Ub_2+b_1Vd_2 
\\ N(c_1Ua_2+d_1Vc_2) & NUc_2+d_1Vd_2 
\end{pmatrix}.
\]
We assume that $p$ is coprime to $N$.
Then if we define 
$\chi(M_1K_s(p^2)M_2)=\chi(\det(d_1Vd_2))$, 
this $\chi$ is well defined.

First, we define operators on $F\in J_{k,\rho_0,*}(\Gamma_0(N),\chi)$,
naively imitating the definition in \cite{eichlerzagier}. 
More theoretical explanation is in \cite{murase} or \cite{kramerarith},
and meaning of our operator will be explained later.

We put $K_s=\Gamma_0(N)K_s(p^2)\Gamma_0(N)$. 
We define the operator $T_s(p^2)$ as follows.
\[
F|T_s(p^2)=\sum_{M\in \Gamma_0(N)\backslash K_s}
\sum_{X\in (\Z/p\Z)^{2n}}\chi(M)^{-1}F|_{k,\rho_0,*}[M]|[X],
\]
where $*$ is holo or skew according to the case $F$ is holomorphic or skew-holomorphic.
Here $X$ is identified with $[(\lambda,\mu),0]\in \cH_n(\Z)$.

We will consider the relation of this operator $T_s(p^2)$ with the usual action of 
a double coset, and also see that $T_s(p^2)$ is well-defined. 
We put $\Gamma^J=\Gamma_0(N)\times \cH_n$ and 
\[
J(K_s)=\Gamma^J \biggl(p^{-1}K_s(p^2)\cdot[(0,0),1]\biggr)\Gamma^J.
\]
For coset representatives $J(K_s)=\bigcup_{j}\Gamma^J h_{j}$, 
the action of $J(K_s)$ 
on Jacobi forms $F$ are defined by 
\[
\sum_{j}\chi(h_{j})^{-1}(F|h_{j}).
\]
Here if  $h_{j}=g\circ X$ for $g\in Sp^+(n,\R)$ and $X\in \cH_{n}(\R)$,
we define $F|h_{j}$ as $F|_{k,\rho_0,*}[g]|[X]$, 
where $*$ is holo or skew according to the case where $F$ is holomorphic 
or skew-holomorphic.
We will consider the representatives of $\Gamma^J\backslash J(K_s)$.
It is clear that representatives can be taken in 
$p^{-1}K_s(p^2)\Gamma_0(N)\cdot \cH_n(\Z)$.  
So, each representative 
can be written as $g\cdot X$ with $g=p^{-1}K_s(p^2)g_0$ for some 
$g_0\in \Gamma_0(N)$ and $X\in \cH_n(\Z)$. 
Now for any $X=([p\lambda,p\mu],\kappa)$ with $\lambda$, $\mu\in \Z^n$ and 
$\kappa\in \Z$, we see that 
\[
gXg^{-1}=[(p\lambda,p\mu)g^{-1}, \kappa]\in \cH_n(\Z),
\]
so, $\Gamma^JgX\subset \Gamma^Jg$. 
Next, we consider a condition that 
$gX_2\in \Gamma^J gX$ for $X$, $X_2\in \cH_n(\Z)$. 
We assume  $hYgX=gX_2$ for some $h\in \Gamma_0(N)$ and 
$Y=[(\lambda_0,\mu_0),\kappa_0]\in \cH_n(\Z)$ with $\lambda_0=(x_1,\ldots,x_n)$ 
and $\mu_0=(y_1,\ldots,y_n)$.
Then we have $Yg=gY'$ where 
\begin{multline*}
Y'=[(\lambda_0,\mu_0)g,\kappa_0]=\\ 
[(p^{-1}x_1,\ldots,p^{-1}x_{n-s},x_{n-s+1},\ldots,x_n,py_1,\ldots,py_{n-s},y_{n-s+1},\ldots,y_n)g_0,\kappa_0].
\end{multline*}
Since we have $hgY'=gX_2X^{-1}$ and 
$Sp(n,\Q)\cdot\cH_n(\Q)$ is a semi-direct product, we have 
$hg=g$ and $Y'=X_2X_1^{-1}$. Since $X_2$, $X_1\in \cH_n(\Z)$, we have 
$Y'\in \cH_n(\Z)$, so $x_1$, \ldots, $x_{n-s}\in p\Z$. 
If we write $X_2X^{-1}=[(\lambda,\mu),\kappa]$, then 
the $n+1$ to $2n-s$ components of $(\lambda,\mu)g_0^{-1}$ are 
in $p\Z$. So there are exactly $p^{n+s}$ elements of $(\Z/p\Z)^{2n}$ 
such that $gX$ is equivalent to $gX_2$. 
This means also that 
there are exactly $p^{n+s}$ elements of 
$\Gamma_0(N)\backslash (p^{-1}K_s)
\times (\Z/p\Z)^{2n}$ for a fixed left $\Gamma^J$ equivalence class.
In other words, the operator  
$T_s(p^2)$ is $p^{n+s}$ times the usual double coset 
action of $J(K_s)$. 
Since the shape of representatives of the double coset $J(K_s)$ depends  
on $g$ and a little more complicated than $T_s(p^2)$, we use the operator $T_s(p^2)$ 
instead of $J(K_s)$ to make calculation simpler.

Next we calculate the Fourier coefficient of 
$F|T_s(p^2)$. 
Let $V_s(p^2)$ be a complete set of representatives of
$\Gamma_0(N)\backslash K_s$. Under the assumption that 
$p$ is coprime to $N$, it is well known that 
elements of $V_s(p^2)$ can be taken as 
\[
M=\begin{pmatrix} p^2d^{-t} & b \\ 0 & d \end{pmatrix}
\]
for some $b$, $d \in M_n(\Z)$.
More precisely, we put 
\[
d_{ij}=\begin{pmatrix} 1_{n-i-j} & 0 & 0 \\ 0 & p1_i & 0  \\ 0 & 0 & p^21_j \end{pmatrix}.
\]
Write 
\[
b_0=\begin{pmatrix} 0 &0 &0 \\ 0 & a_1 & pb_1^t \\ 0 & b_1 & b_2 \end{pmatrix}.
\]
Then $V_{s}(p^2)$ can be taken as the set consisting of 
\[
M=
\begin{pmatrix} p^2d_{ij}^{-1} & b_0 \\ 0 & d_{ij} \end{pmatrix}
\begin{pmatrix} u^{-t} & 0 \\ 0 & u \end{pmatrix},
\]
where $u$ runs over representatives of $(GL_n(\Z)\cap d_{ij}^{-1}GL_n(\Z)d_{ij})\backslash GL_n(\Z)$,  
$a_1\in Sym_i(\Z)$ are representatives $\bmod p$ and $rank(a_1\bmod p)=i-s$, 
$b_2 \in Sym_j(\Z)$ are representatives $\bmod\ p^2$, $b_1\in M_{ji}(\Z)$ are 
representatives $\bmod\ p$, and 
$i$, $j$ run over non-negative integers such that $s\leq i$, $i+j\leq n$. 
 (See \cite{zhuravlevHecke}, or \cite{andrianovzhuravlev}
Chapter 3, Lemma 4.9). 
For a holomorphic or a skew-holomorphic Jacobi form $F$, 
we write the Fourier expansion as 
\[
F(\tau)=\sum_{T\in L, r\in \Z^n}A(T,r)e(Tr(T\tau))e(rz^t),
\]
or
\[
F(\tau)=\sum_{T\in L,r\in \Z^n}A(T,r)e\biggl(Tr\bigl(T\tau-2i(T-\frac{r^tr}{4})Im(\tau)\bigr)\biggr)e(rz^t).
\]
We denote by $A(T,r;T_s(p^2))$ the Fourier coefficient of 
$F|T_s(p^2)$.
For any $d\in GL_n(\R)$, we put 
\[
w(d):=w_{k,\rho_0}(d)=\det(d)^k\rho_0(d),
\]
where we realize the representation space $V$ 
of $\rho_0$ so that $\rho_0(d)$ has real coefficients.

\begin{lemma}\label{JacobiHeckecoeff}
We assume that $p$ is coprime to $N$. 
We fix $k$ and $\rho_0$ and define $w(d)$ as above.
We fix an integer $s$ with $0\leq s\leq n-1$. For any holomorphic or skew-holomorphic Jacobi form of 
$\Gamma_0(N)$ of weight $det^k \rho_0$ of index one 
with character $\chi$, we have 
\begin{align*}
&A(T,r;T_s(p^2))=p^n\sum_{M}\chi(M)^{-1}\sum_{\lambda\in (\Z/p\Z)^n}
 w(p^{-1}d)^{-1}
 \\ & \qquad \times 
A\biggl(\frac{1}{p^2}d\bigl(T-\frac{1}{2}(r^t\lambda+\lambda^tr)+\lambda^t\lambda\bigr)d^t,\frac{(r-2\lambda)d^t}{p}\biggr)
\\ & \qquad \times e\biggl(Tr\biggl(\frac{1}{p^2}\biggl(T-\frac{r^tr}{4}\biggr)d^tb\biggr)\biggr)
e\biggl(\frac{1}{4p^2}(r-2\lambda)d^tb(r-2\lambda)^t\biggr),
\end{align*}
where $M=\begin{pmatrix} p^2d^{-t} & b \\ 0 & d \end{pmatrix}$ runs over
$V_s(p^2)$ and we regard $A(T,r)=0$ if $T\not\in L^*$ or $r \not\in \Z^n$.
\end{lemma}

\begin{proof}
First, we assume that $F$ is holomorphic and write 
\[
F=\sum_{T_0\in L,r_0\in \Z^n}A(N,r)e(Tr(T\tau))e(rz^t).
\]
Then by definition, we have 
\begin{align*}
F|T_s(p^2)& =\sum_{T_0\in L^:,r_0\in \Z^n}
\sum_{\lambda,\mu\in (\Z/p\Z)^n}e(\lambda\tau\lambda^t+2\lambda z^t)w(p^{-1}d)^{-1}
\\
& \times A(T_0,r_0)e(Tr(p^2d^{-1}T_0d^{-t}\tau+T_0bd^{-1})
e(pr_0d^{-t}(z+\lambda\tau+\mu)^t).
\end{align*}
We put $r_1=pr_0d^{-t}$. 
This is in $p^{-1}\Z^n$. Then we see that 
$\sum_{\mu\in \Z^n}e(pr_0d^{-t}\mu^t)=0$ if $r_1\not\in\Z^n$ and 
$=p^n$ if $r_1\in \Z^n$. So we assume $r_1\in \Z^n$. 
Next, we see $e(Tr(T_0bd^{-1}))$. 
If we put
\[
T_1=p^2d^{-1}T_0d^{-t}=u^{-1}(p^2d_{ij}^{-1}T_0d_{ij}^{-1})u^{-t},
\]
then $T_1\in L^*$ if and only if $d_{ij}^{-1}T_0d_{ij}^{-1}\in L$.
Here, if we write $T_0=(T_{lm})_{1\leq l,m\leq 3}$ by block matrices $T_{lm}$, where 
$T_{11}$ is an $(n-i-j)\times (n-i-j)$, $T_{22}$ is an $i\times i$, $T_{33}$ is a $j\times j$ matrix. 
Then we see that 
\[
p^2d_{ij}^{-1}T_0d_{ij}^{-1}=\begin{pmatrix} p^2T_{11} & pT_{12} & T_{13} \\
pT_{12}^t & T_{22} & p^{-1}T_{23} \\
T_{13}^t & p^{-1}T_{23}^t & p^{-2}T_{33} \end{pmatrix} .
\]
If $T_1\not\in L^*$, then we have $\sum_{b_1\bmod p}e(Tr(p^{-1}T_{23}b_1^t+p^{-1}b_1T_{23}^t)=0$
and $\sum_{b_2\bmod p^2}e(Tr(p^{-2}T_{33}b_2))=0$,  
so we assume $T_1\in L^*$.
Now in the formula of $F|T_s(p^2)$, the exponential term containing $\tau$ part is written as 
\begin{equation}\label{taupart}
e(Tr(T_0(p^2d^{-t}\tau d^{-1}))+\lambda\tau\lambda^t+pr_0d^{-t}\tau\lambda^t). 
\end{equation}
Here 
\[
pr_0d^{-t}\tau\lambda^t=Tr(\lambda^tr_1\tau)=Tr\biggl(\frac{1}{2}(\lambda^t r_1+r_1^t\lambda)\tau)
\biggr).
\]
So, writing 
\begin{equation}\label{defT}
T=p^2d^{-1}T_0d^{-t}+\lambda^t\lambda+\frac{1}{2}(\lambda^tr_1+r_1^t\lambda)
\end{equation}
then \eqref{taupart} is written as $e(Tr(T\tau))$.
Here $\lambda^t\lambda+(\lambda^tr_1+r_1^t\lambda)\in L^*$, so 
$T \in L^*$ if and only if $T_1 \in L^*$.
We may also write 
\[
T_0=\frac{1}{p^2}d\biggl((T-\frac{1}{4}r^tr)+\frac{1}{4}(r_1-2\lambda)^t(r-2\lambda)\biggr)d^t.
\]
On the other hand, the part of the exponents  containing $z$ is given by 
\[
e((r_1+2\lambda)z^t).
\]
If we put 
\begin{equation}\label{defr}
r=r_1+2\lambda,
\end{equation} 
then we have 
\[
r_0=\frac{1}{p}(r-2\lambda)d^t.
\]
Gathering all the above calculations, the proof for the holomorphic case
is now finished.
The proof for the  skew-holomorphic case is almost the same.
The different part is the action on 
the exponent containing $Im(\tau)$.
Here $Im(\tau)$  does not change by the real translation of $\tau$, so 
$Im(\tau)$ will be changed to $p^2d^{-t}Im(\tau)d^{-1}$, and
$e(Tr((4T_0-r_0^tr_0)Im(\tau))$ will be changed to 
$e(Tr((4T_1-r_1^tr_1)Im(\tau))$ in the above notation. 
But we can show that 
\[
4T-r^tr=4T_1-r_1^tr_1
\]
by a direct calculation, where $T$ and $r$ are defined as in \eqref{defT}, \eqref{defr}.
In fact, this relation is automatically satisfied since $F|T_s(p^2)$ is again 
a skew-holomorphic Jacobi forms and its Fourier expansion is unique.
Anyway, our proof is also valid for the skew-holomorphic case.
\end{proof}

\subsection{Hecke operators on Siegel modular forms of half-integral weight}
We define the metaplectic cover $\widetilde{GSp}^+(n,\R)$ of $GSp^+(n,\R)$
by
\begin{align*}
& \widetilde{GSp}^+(n,\R)=
\\ & \left\{
\xi=(M,\varphi(\tau))\left|
\begin{array}{l} M\in GSp^+(n,\R), \\
\varphi;\fH_n\rightarrow \C^{\times} \text{ is a holomorphic function such that}\\
|\varphi(\tau)|^2=|\det(n(g)^{-1/2}(c\tau+d))|.
\end{array}\right.
\right\}.
\end{align*} 
We embed $\Gamma_0(4N)$ in $\widetilde{GSp}^+(n,\R)$ by 
\[
\Gamma_0(4N)\ni M \rightarrow \biggl(M,\frac{\vartheta(M\tau)}{\vartheta(\tau)}\biggr),
\]
and denote the image of this map by $\widetilde{\Gamma_0(4N)}$. 
We put 
\[
\widetilde{K_s}(p^2)=(K_s(p^2),p^{(n-s)/2}))
\]
We put 
\[
\widetilde{T_s}(p^2)=\widetilde{\Gamma_0(4N)}\widetilde{K_s}(p^2)\widetilde{\Gamma_0(4N)}.
\]
Then for an odd prime $p$ that is coprime to $N$,
a complete set of representatives of 
\[
\widetilde{\Gamma_0(4N)}\backslash \widetilde{T_s(p^2)}
\]
is given in \cite{zhuravlevHecke} and \cite{andrianovzhuravlev}.
For an $i\times i$ integral symmetric matrix $a_1$, we put $r=rank(a_1\bmod p)$. 
Since $p$ is odd, it is well-known that 
there exists a unimodular matrix $v\in GL_i(\Z)$ such that 
\[
va_1v^t\equiv \begin{pmatrix} a_1' & 0 \\ 0 & 0 \end{pmatrix} \bmod p
\]
for some $a_1'\in M_r(\Z)$ with $\det(a_1')\not\equiv 0 \bmod p$. 
We define $\epsilon_p$ to be $1$ if $p\equiv 1 \bmod 4$ and 
$i=\sqrt{-1}$ if $p\equiv 3 \bmod 4$.
We define $\epsilon(a_1)$ by 
\[
\epsilon(a_1)=\epsilon_p^r\left(\frac{\det(a_1')}{p}\right),
\]
where $\left(\frac{+}{p}\right)$ is the Legendre symbol.
Then we have
\[
\widetilde{\Gamma_0(4N)}\backslash \widetilde{T_s}(p^2)
=
\{\widetilde{M}=(M,\epsilon(a_1)p^{(i+2j-n)/2}); M\in V_s(p^2)\}.
\] 
Let $V$ be the representation space of $\rho_0$. 
For any $V$-valued holomorphic function $h$ on $\fH_n$ and $\xi=(g,\phi(\tau))
\in \widetilde{GSp}^+(n,\R)$, we put 
\[
h|_{k-1/2,\rho0}[\xi]=\phi(\tau)^{1-2k}\rho_0(n(g)^{-1/2}(c\tau+d))^{-1}
h(g\tau).
\]
On $h\in M_{k-1/2,\rho_0}(\Gamma_0(4N),\chi\psi^{\ell})$, we define the action of 
the Hecke operator $\tilde{T}_{s}(p^2)$  by 
\[
h|\tilde{T_s}(p^2)=\sum_{\xi\in \widetilde{\Gamma_0(4N)}\backslash \tilde{T_s}(p^2)}
\chi(M(\xi))^{-1}\psi(M(\xi))^{\ell}h|[\xi]
\]
where we write $\xi=(M(\xi),\phi(\tau))$. 

\begin{theorem}\label{Heckecomparison}
Let $F$ be a holomorphic or skew-holomorphic Jacobi form of weight $\det^k \rho_0$ 
of index one with character $\chi$. 
Then for any odd prime $p$ that is coprime to $N$, any $s \in \Z$ with $0\leq s<n$,
and for the isomorphism $\sigma$ in Theorem \ref{bijection}, we have 
\[
\sigma(F|_{k,\rho_0}T_s(p^2))
=
p^{(3n+s)/2}\left(\frac{-1}{p}\right)^{(k+\delta)s}
\sigma(F)|_{k-1/2,\rho_0}\tilde{T_s}(p^2),
\] 
where $\delta=0$ if $F$ is holomorphic and $1$ if $f$ is skew-holomorphic.
\end{theorem}

We first show the following Lemma.
\begin{lemma}\label{halfcoeff}
For $h\in M_{k-1/2,\rho_0}(\Gamma_0(4N),\chi\psi^{\ell})$, write the Fourier 
expansion as $h(\tau)=\sum_{T\in L^*}C(T)e(Tr(T\tau))$. Denote by 
$C(T;\tilde{T_s}(p^2))$ be the Fourier coefficient of 
$h|\tilde{T_s}(p^2)$. Then we have 
\begin{align*}
C(T;\tilde{T_s}(p^2))
& =
p^{-n/2}\sum_{M\in V_s(p^2)}\chi(M)^{-1}\left(\frac{-1}{p}\right)^{ks+(k+\ell)i}\epsilon(a_1)p^{(i+2j)/2}
\\ & \quad \times 
w(p^{-1}d)^{-1}C\biggl(\frac{1}{p^2}(dTd^t)\biggr)e\bigg(Tr(\frac{1}{p^2}Td^tb)\biggr).
\end{align*}
\end{lemma}

\begin{proof}
For  
\[
h(\tau)=\sum_{T\in L^*}C(T)e(Tr(T\tau)),
\]
noting that $\varphi(\tau)^{1-2k}=\varphi(\tau)\varphi(\tau)^{-2k}$, the form
$h|\tilde{T_s}(p^2)$ is given by 
\begin{align*}
& \sum_{M\in V_s(p^2)}\chi(M)^{-1}\psi(M)^{\ell}
(\epsilon(a_1)p^{\frac{i+2j-n}{2}})\rho_0(p^{-2}d)^{-1}\biggl(\epsilon_p^{i-s}\left(\frac{\det(a_1')}{p}\right)\biggr)^{-2k} 
\\ & \quad \times p^{-k(i+2j-n)}
\sum_{T\in L^*}C(T)e(Tr(p^2d^{-1}Td^{-t}\tau))
e(Tr(Tbd^{-1})).
\end{align*}
Here by the same argument as in the proof of Lemma \ref{JacobiHeckecoeff},
we have $\sum_{b_1,b_2}e(Tr(Tbd^{-1})=0$ unless $p^2d^{-1}Td^{-t}\in L^*$. 
We have $\epsilon_p^2=\left(\frac{-1}{p}\right)$. So 
we have 
\[
\biggl((\epsilon_p)^{i-s}\biggl(\frac{\det(a_1')}{p}\biggr)\biggr)^{-2k}
=
\left(\frac{-1}{p}\right)^{k(i-s)}.
\]
On the other hand, we have 
$
\psi(M)=\left(\frac{-1}{p^{i+2j}}\right)=\left(\frac{-1}{p}\right)^{i}, 
$
so gathering these two terms, we have 
$
\left(\frac{-1}{p}\right)^{i\ell+k(i-s)}.
$
Also noting that $p^{-i-2j+n}=\det(p^{-1}\det(d))^{-1}$, we have 
\[
w(p^{-1}d)^{-1}=p^{-k(i+2j-n)}\rho_0(p^{-1}d)^{-1}.
\]
So we prove Lemma.
\end{proof}

\begin{proof}[Proof of Theorem \ref{Heckecomparison}]
By our definition of $\sigma$, 
for the Fourier coefficient $A(T,r)$ of a Jacobi form $F$, 
the Fourier coefficient $C(T)$ of $\sigma(F)$ is given by 
\[
A(T,r)=C((-1)^{\delta}(4T-r^tr)).
\]
Here $A(T,r)$ depends only on $4T-r^tr$, so the coefficient
\[
A\biggl(\frac{1}{p^2}d\biggl(T-\frac{1}{2}(r^t\lambda+\lambda^t r)\biggr)d^t,\frac{(r-2\lambda)}{p}d^t
\biggr)
\]
depends only on $\frac{1}{p^2}d(4T-r^tr)d^t$ and does not depend on $\lambda$, 
Since we assumed that $p\neq 2$, 
we can replace $a_1$, $b_1$, $b_2$ by $(-1)^{\delta}4a_1$, $(-1)^{\delta}4b_1$, $(-1)^{\delta}4b_2$,
taking representatives of $a_1$, $b_1 \bmod p$ and $b_2\bmod p^2$. 
So we have 
\begin{align*}
& A(T,r;T_s(p^2)) =p^n\sum_{M\in V_s(p^2)}\chi(M)^{-1}w(p^{-1}d)^{-1}
C\biggl((-1)^{\delta}\frac{1}{p^2}d(4N-r^tr)d^t\biggr)\\
& \times e\biggl(Tr\biggl((-1)^{\delta}\frac{1}{p^2}(4N-r^r)d^tb\biggr)\biggr)
\sum_{\lambda\in (\Z/p\Z)^n}e\biggl((-1)^{\delta}\frac{1}{p^2}(r-2\lambda) d^tb(r-2\lambda)^t\biggr).
\end{align*} 
Here we have $d^tb=u^td_{ij}b_0u$. We put 
\[
(r-2\lambda)u^t=(x_0,x_1,x_2),
\]
where $x_0$, $x_1$, $x_2$ are vectors of length $n-i-j$, $i$, and $j$, respectively.
Since $\lambda$ runs over $(\Z/n\Z)^n$, the vector $r-2\lambda$ does also. 
We should also have $p^{-1}(r-2\lambda)d^t\in \Z^n$, so 
we should have $x_0\equiv 0 \bmod p$. 
So if we put 
\[
E=\sum_{\lambda \bmod p}e\biggl(\frac{1}{p^2}(r-2\lambda)d^tb(r-2\lambda)^t\biggr)
\]
for a fixed $b$, $d$, then we have  
\begin{align*}
E& =
\sum_{x_1\in (\Z/p\Z)^i, x_2\in (\Z/p\Z)^j}e
\biggl(x\begin{pmatrix} 0 & 0 & 0 \\ 0 & a_1/p & b_1^t \\ 0 & b_1 & b_2 \end{pmatrix} x^t\biggr).
\\ &
= p^j\sum_{x_1\in (\Z/p\Z)^i}e\biggl((-1)^{\delta}\frac{1}{p}x_1a_1x_1^t\biggr)
\\
& = p^{j+s}\sum_{x_1'\in (\Z/p\Z)^{i-s}}e\biggl((-1)^{\delta}\frac{1}{p}x_1'a_1'(x_1')^{t}\biggr)
\end{align*}
Since $p\neq 2$, we may diagonalize $a_1'$ by $v_1(a_1)'v_1^t$ for some $v_1\in GL_i(\Z/p\Z)$.  
Writing $a_1'=(\alpha_1,\ldots,\alpha_{i-s})$, the above exponential sum is given by 
\[
E=p^{j+s}\prod_{m=1}^{i-s}\sum_{y_m\bmod p}e((-1)^{\delta}\alpha_m y_m^2)
\]
As is well-known by the formula of the Gauss sum, we have 
\[
\sum_{y\bmod p}e(\alpha y^2)=\left(\frac{\alpha}{p}\right)\epsilon_p\sqrt{p},
\]
so we have  
\[
E=p^{j+s}\left(\frac{\det(a_1')}{p}\right)\left(\frac{-1}{p}\right)^{(i-s)\delta}\epsilon_p^{i-s}p^{\frac{i-s}{2}}.
=\epsilon(a_1)p^{\frac{i+2j+s}{2}}\left(\frac{-1}{p}\right)^{\delta(i-s)}.
\]
We have $\delta\equiv k+\ell \bmod 2$, so $\left(\frac{-1}{p}\right)^{ks+(k+\ell)i}
=\left(\frac{-1}{p}\right)^{ks+\delta i}$, and we have 
\begin{align*}
& A(T,r;T_s(p^2))
\\ & =
p^{\frac{3n+s}{2}}\left(\frac{-1}{p}\right)^{(k+\delta)s}
p^{-n/2}\sum_{M\in V_s(p^2)}\chi(M)^{-1}\left(\frac{-1}{p}\right)^{ks+\delta i}
\epsilon(a_1)p^{\frac{i+2j}{2}}w(p^{-1}d)^{-1}
\\ & \times C\biggl((-1)^{\delta}\frac{1}{p^2}d(4T-r^tr)d^t\biggr)
e\biggl(Tr\biggl((-1)^{\delta}\frac{1}{p^2}(4T-r^tr)d^tb\biggr)\biggr).
\end{align*}
By using Lemma \ref{halfcoeff}, we prove Theorem.
\end{proof}

\begin{remark}
If $N$ is odd, we can define the Hecke operator $T_s(p^2)$ for Jacobi forms
for $p=2$. 
So it is natural to regard the corresponding operator on $M_{k-1/2,\rho_0}(\Gamma_0(4N),\chi\psi^{\ell})$ 
through the isomorphism $\sigma$ as a Hecke operator on $M_{k-1/2,\rho_0}(\Gamma_0(4N),\chi\psi^{\ell})$  at $p=2$. This definition was used effectively in \cite{ibuhalf}. 
\end{remark}

\end{document}